\documentclass[a4paper,fleqn]{cas-sc}

\usepackage[numbers]{natbib}

\usepackage{ifpdf}
\usepackage{lipsum}
\usepackage{epstopdf}
\ifpdf
  \DeclareGraphicsExtensions{.eps,.pdf,.png,.jpg}
\else
  \DeclareGraphicsExtensions{.eps}
\fi

\usepackage{amsopn}

\usepackage{tensors}
\usepackage{algorithm,algpseudocode}
\usepackage{bookmark}
\usepackage{diagbox}
\usepackage{tikz}
\usetikzlibrary{positioning}
\usetikzlibrary{cd}
\usetikzlibrary{3d, calc, decorations.pathreplacing, positioning}
\usetikzlibrary{matrix, positioning, 3d, patterns}
\usepackage{tabularx}
\usepackage{stmaryrd}
\usepackage{hyperref}
\makeatletter
\@ifpackageloaded{stix}{}{\usepackage{latexsym}}
\makeatother
\usepackage{delarray,epsfig}
\usepackage{listings}
\usepackage{float}
\usepackage{textcomp}
\usepackage[nolist,nohyperlinks]{acronym}
\usepackage[section]{placeins}
\usepackage{siunitx}
\usepackage{subcaption}
\usepackage{balance}
\usepackage{dirtytalk}
\usepackage{bm}

\graphicspath{{fig/}}

\usepackage[capitalize,nameinlink]{cleveref}

\Crefname{ALC@unique}{Line}{Lines}

\newtheorem{theorem}{Theorem}
\newtheorem{lemma}[theorem]{Lemma}

\crefname{claim}{Claim}{Claims}
\newdefinition{definition}{Definition}
\newdefinition{remark}{Remark}
\newdefinition{hypothesis}{Hypothesis}
\crefname{hypothesis}{Hypothesis}{Hypotheses}

\newproof{proof}{Proof}
\AtEndEnvironment{proof}{\qed}

\DeclareMathOperator{\diag}{diag}

\newcommand{\R}{\mathbb{R}}

\newcommand\bigO[1]{{\ensuremath{\mathcal{O}\left(#1\right)}}}       

\newcommand\Prob[1]{{\ensuremath{\mathbb{P}\left(#1\right)}}}        
\newcommand\ExV[1]{{\ensuremath{\mathbb{E}\left[#1\right]}}}         
\newcommand\var[1]{{\ensuremath{\mathbb{\text{var}}\left(#1\right)}}}         

\newcommand{\Mx}[2][]{\bm{#1{\MakeUppercase{#2}}}} 		
\newcommand{\T}[2][]{#1{\mathbf{\cal{#2}}}} 						

\newcommand{\kr}{\odot}
\newcommand{\kron}{\otimes}
\newcommand{\bmat}[1]{\begin{bmatrix} #1 \end{bmatrix}}

\newcommand{\col}[1]{\texttt{col}(#1)}
\newcommand{\row}[1]{\texttt{row}(#1)}

\newcommand{\trace}[1]{\texttt{tr}(#1)}
\newcommand{\tracesub}[2]{\texttt{tr}_{#2}(#1)}
\newcommand\reshape[2]{\ensuremath{ \text{reshape}\left(#1 \;, [ #2 ]\right)  }}
\newcommand{\qr}[1]{\texttt{QR}(#1)}
\newcommand{\svd}[1]{\texttt{svd}(#1)}
\newcommand{\eig}[1]{\texttt{eig}(#1)}

\algnewcommand{\IfThenElse}[3]{\State \algorithmicif\ #1\ \algorithmicthen\ #2\ \algorithmicelse\ #3} 
\algnewcommand{\IfThen}[2]{\State \algorithmicif\ #1\ \algorithmicthen\ #2} 

\crefname{ALG@line}{line}{lines}
\Crefname{ALG@line}{Line}{Lines}
\makeatletter
\renewcommand{\p@ALG@line}{\thealgorithm.}
\renewcommand{\theHALG@line}{\thealgorithm.\arabic{ALG@line}}
\renewcommand{\theALG@line}{\thealgorithm.\arabic{ALG@line}}
\makeatother
\newcommand{\algname}{}
\newcommand{\alglabel}[1]{\label{\algname:#1}}

\makeatother

\newcommand{\h}[1]{\mathcal{H} \left(#1\right)}
\let\textcaronaccent\v
\DeclareRobustCommand{\v}[1]{\ifmmode\mathcal{V}\left(#1\right)\else\textcaronaccent{#1}\fi}
\let\llangle\undefined
\let\rrangle\undefined
\makeatletter
\newsavebox{\@brx}
\newcommand{\llangle}[1][]{\savebox{\@brx}{\(\m@th{#1\langle}\)}%
  \mathopen{\copy\@brx\kern-0.5\wd\@brx\usebox{\@brx}}}
\newcommand{\rrangle}[1][]{\savebox{\@brx}{\(\m@th{#1\rangle}\)}%
  \mathclose{\copy\@brx\kern-0.5\wd\@brx\usebox{\@brx}}}
\makeatother

\allowdisplaybreaks

\makeatletter
\newcommand*{\addFileDependency}[1]{
  \typeout{(#1)}
  \@addtofilelist{#1}
  \IfFileExists{#1}{}{\typeout{No file #1.}}
}
\makeatother

\ifpdf
\hypersetup{
  pdftitle={Randomized TT Incremental},
  pdfauthor={Authors}
}
\fi

\begin{document}
\let\WriteBookmarks\relax
\def\floatpagepagefraction{1}
\def\textpagefraction{.001}

\shorttitle{Randomized Incremental TT Decomposition with Applications to DMD}

\shortauthors{M. Martínez Aguilar et~al.}

\title{Randomized Incremental Tensor Train Decomposition with Applications to Dynamic Mode Decomposition}
\tnotemark[1]

\tnotetext[1]{This work was funded in part by the European Research Council (ERC) under the European Union’s Horizon 2020 research and innovation program (grant agreement No 810367); and the Ada Lovelace Centre Programme at the Scientific Computing Department, STFC.}

\author[1]{Mariana {Martínez Aguilar}}[orcid=0009-0002-1043-2125]

\cormark[1]

\ead{mariana.martinezaguilar@epfl.ch}


\affiliation[1]{organization={Institute of Mathematics, EPFL},
            city={Lausanne},
            country={Switzerland}}

\author[2]{Hussam {Al Daas}}[orcid=0000-0001-9355-4042]

\ead{hussam.al-daas@stfc.ac.uk}


\affiliation[2]{organization={Scientific Computing Department, STFC, Rutherford Appleton Laboratory},
            city={Didcot},
            postcode={OX11 0QX},
            country={UK}}

\author[1,3]{Laura Grigori}[orcid=0000-0002-5880-1076]

\ead{laura.grigori@epfl.ch}


\affiliation[3]{organization={PSI Center for Scientific Computing, Theory and Data},
            city={Villigen PSI},
            country={Switzerland}}

\cortext[1]{Corresponding author}

\begin{abstract}
 We consider the problem of incrementally updating the Tensor Train (TT) decomposition of tensors in the streaming setting, without forming the full tensor. This paper proposes two new randomized algorithms for processing tensors in batches: a fixed-rank method and an adaptive one. In comparison to existing methods, our algorithms rather than only expanding the basis, they can also change it, allowing for lower TT ranks and reducing the loss of orthogonality. We introduce a new partial contractions algorithm for sketching tensors not given in TT format. The main application is to Dynamic Mode Decomposition (DMD), which, combined with our method, results in streaming Tensor Train Dynamic Mode Decomposition (sTT-DMD). Unlike its matrix counterpart, sTT-DMD can efficiently process high-dimensional snapshots that are too large for matrix based streaming DMD. Using snapshots from 2D and 3D simulations, we show the speedup achieved by sTT-DMD. For the 3D case, we show that the matrix streaming DMD methods exceed a $10^{3}$ second time limit when 1000 or more snapshots are considered in the accumulation matrix. In contrast, sTT-DMD is able to process snapshot sets for moderately sized batches in a streaming way and yields consistently low residuals. We show the performance of our fixed-rank and adaptive methods with numerical experiments, including tensors obtained by sampling multivariate functions on tensor-product grids. Compared to existing streaming Tensor Train approaches, our adaptive algorithm achieves up to $20\times$ speedup and $80-100 \times$ higher compression compared to TT-ICE while obtaining the desired level of accuracy. Our fixed-rank method obtains around $8\times$ speedup while keeping the relative error several orders of magnitude lower than other algorithms. 
\end{abstract}




\maketitle

\section{Introduction} 
\label{sec:introduction}

Tensors arise as high dimensional generalizations of matrices. Their compression algorithms have been of utmost importance for a growing range of problems in scientific computing, data analysis and machine learning. Commonly used tensor formats include CP decomposition, Tucker, and Tensor Train (TT). The TT format is a low-rank approximation that originated in the quantum chemistry community, Oseledets \cite{oseledets_tensor-train_2011} introduced it to the numerical linear algebra field. The cost of storing this factorization, $\bigO{dnr^{2}}$, grows linearly with respect to the number of dimensions, or modes, whereas the full tensor needs $n^{d}$ entries.

In many applications data becomes available incrementally or can be processed only in parts due to storage issues, we refer to this as a tensor stream. We call this setup the streaming problem, the tensor obtained by successively appending, or concatenating, tensor slices is referred to as the accumulation tensor. In such cases, after computing an initial factorization, it might be prohibitively expensive to form the full tensor again, append new data and then recompute the factorization to obtain the accumulation tensor. The problem only worsens when the final number of increments is unknown as ranks cannot be fixed or approximated in advance. Fast and reliable incremental algorithms for tensor factorizations are required in this context. As shown in the numerical experiments, existing algorithms such as TT‑ICE suffer from poor compression and rank growth. Many of them are based on block Gram-Schmidt, which has been shown to suffer from loss of orthogonality \cite{carson_loss_2025} if not treated properly. We address the tensor streaming problem in this work and propose two randomized algorithms to mitigate the aforementioned challenges: the first algorithm has a fixed rank while the second one adapts the rank to reach a prescribed accuracy.

The question of the incremental TT decomposition is, given a previously computed TT factorization, how can we update it such that it represents the new accumulation tensor. This problem can be seen as updating a basis if the initial TT tensor is left orthogonal. Given the elements of this factorization, how good of a basis are they, not only for the original tensor, but also for the new incoming one?  

\paragraph{Our idea}
We incorporate ideas from the randomized range finder to efficiently approximate a good basis for the accumulation tensor, resulting in two algorithms: a fixed-rank and an adaptive one. Randomization results not only in fast computations but also in flexibility for the basis used. Instead of just expanding the basis we already have from the original TT tensor, our algorithms are able to change it to find a better representation.

\section{Background}
\label{sec:background}

In this section, we first introduce our notation, then we provide the necessary background for the tools used in our randomized TT algorithms.

\subsection{Notation}
\label{subsec:notation}

\begin{figure}[pos=!htbp]
    \centering
    \includegraphics[width=0.8\linewidth]{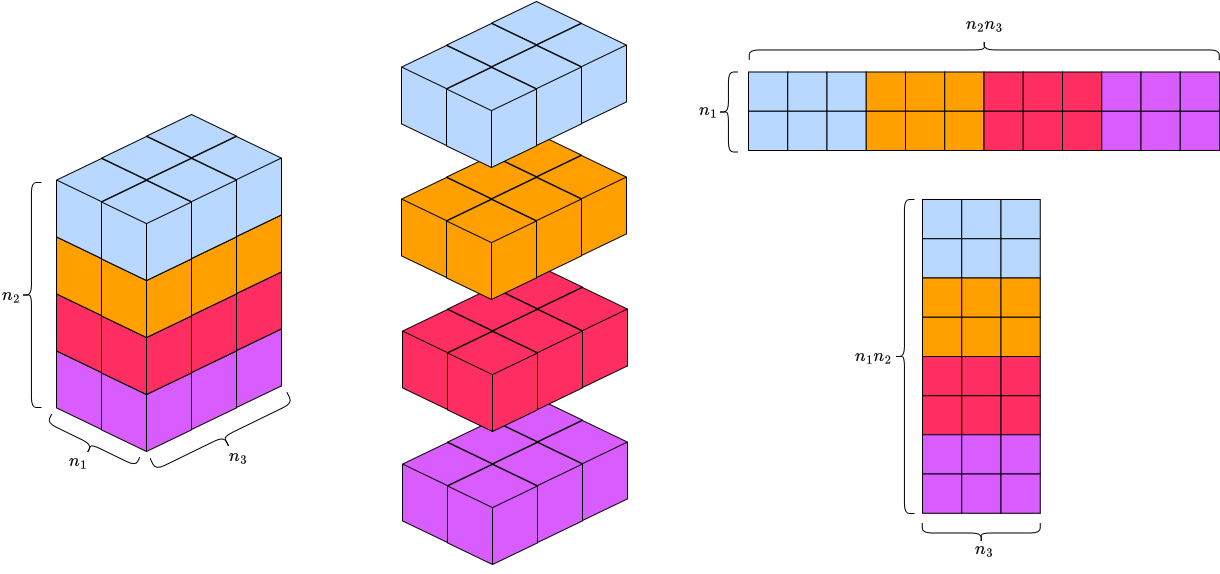}
    \caption{Horizontal and vertical unfoldings of a $3$-order tensor}
    \label{fig:horizonal_vertical_unfoldings}
\end{figure}

We use boldface Euler script for tensors $\T{X}$, capital boldface for matrices $\Mx{A}$, lowercase for vectors $x$, and lowercase or Greek for scalars $\alpha, s$. $\Mx{I}$ represents the identity matrix of a prespecified size, $\col{\bullet}$ and $\row{\bullet}$ denote the number of columns and rows of a matrix respectively. For indexing the entries of tensors, we adopt MATLAB-like conventions. For example, an entry of a $d$-order tensor or $d$-way tensor $\T{X} \in \R^{n_{1} \times n_{2} \times \cdots \times n_{d}}$ is specified with a set of $d$ indices $\T{X}[i_{1}, i_{2}, \ldots, i_{d}]$. For indexing entries of a matrix $\Mx{A}$ we use lowercase and subscripts, for example the $(i,j)$ entry of $\Mx{A}$ is specified as $a_{i,j}$. A column fiber, $\T{X}[:, i_{2}, i_{3}]$ is the result of fixing the last two indices of a $3$-way tensor, a row fiber from fixing all but the second index $\T{X}[i_{1}, :, i_{3}]$, and a tube fiber results when the first two indices are fixed $\T{X}[i_{1}, i_{2}, :]$. For a $3$‑way tensor, $\T{X}[i_{1}, :, :]$ is called the $i_{1}$-th horizontal slice, $\T{X}[:, i_{2}, :]$ the $i_{2}$-th lateral slice, and $\T{X}[:, :, i_{3}]$ the $i_{3}$-th frontal slice. Similar notions for higher dimensional tensors do not have specific names. For a $d$-order tensor, $\T{X}_{(1:k)} \in \R^{n_{1}n_{2}\cdots n_{k} \times n_{k+1} \cdots n_{d}}$ is the mode-$k$ unfolding in which the first $k$ modes define the row indices and the last $d-k$ ones the column indices. In particular, for a $3$-order tensor a horizontal unfolding, $\h{X} \in \R^{n_{1} \times n_{2}n_{3}}$ corresponds to the mode-$1$ unfolding and the vertical unfolding, $\v{X} \in \R^{n_{1}n_{2} \times n_{3}}$, to the mode-$2$ unfolding. A visual example of how these unfoldings are formed can be seen in \cref{fig:horizonal_vertical_unfoldings}. Let $\Mx{A} \in \R^{m \times n_{k}}$, the mode-$k$ product of the tensor $\T{X} \in \R^{n_{1} \times \cdots \times n_{d}}$ and $\Mx{A}$, denoted $\T{Y} = \T{X} \times_{k} \Mx{A} \in \R^{n_{1} \times \cdots \times m \times \cdots \times n_{d}}$, is a contraction along the mode $k$. The (Frobenius) norm of a tensor is $\| \T{X} \|_{F} = \left( \sum_{i_{1}, \ldots, i_{d}} \T{X}[i_{1}, \ldots, i_{d}]^{2} \right)^{1/2}$ and equals the Frobenius norm of any of its unfoldings.
The Kronecker product of vectors or matrices is denoted by $\kron$. For the matrices $\Mx{A} \in \R^{m \times n}$, $\Mx{B} \in \R^{p \times q}$ such product $\Mx{A} \kron \Mx{B} \in \R^{mp \times nq}$ is defined as
\begin{align*}
    \Mx{A} \kron \Mx{B} &= \begin{bmatrix}
    a_{1,1} \Mx{B} & \cdots & a_{1,n} \Mx{B} \\
    \vdots & \ddots & \vdots \\
    a_{m,1} \Mx{B} & \cdots & a_{m,n} \Mx{B} \\
    \end{bmatrix}.
\end{align*}
The Khatri-Rao product (KRP) between the matrices $\Mx{A} \in \R^{m \times n}$ and $\Mx{B} \in \R^{p \times n}$, $\Mx{A} \kr \Mx{B} \in \R^{pm \times n}$, is the column-wise Kronecker product,
\begin{align*}
    \Mx{A} \kr \Mx{B} &= \begin{bmatrix}
        a_{:,1} \kron b_{:,1} & \cdots & a_{:,n} \kron b_{:,n}
    \end{bmatrix}.
\end{align*}

\subsection{Tensor Train}
\label{ssec:tensor_train}
\begin{figure}[pos=!htbp]
    \centering
    \includegraphics[width=0.8\linewidth]{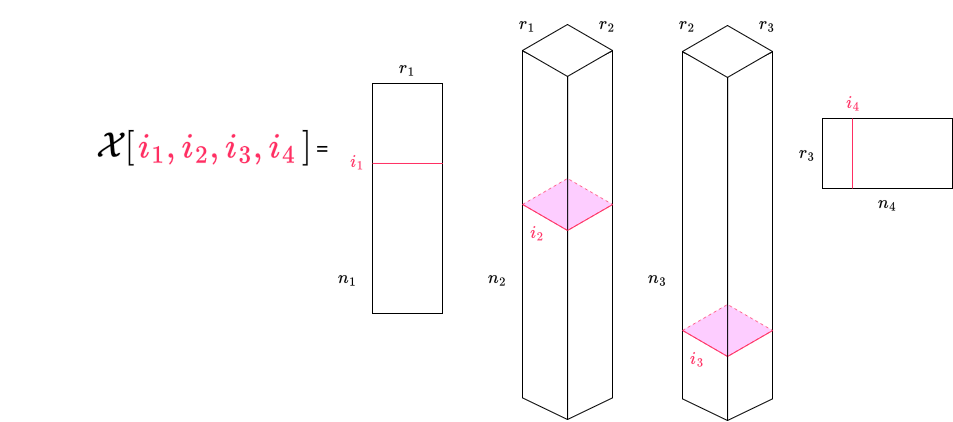}
    \caption{Example of a tensor in TT format for $d = 4$.}
    \label{fig:tt_entries}
\end{figure}

A $d$-order tensor $\T{X} \in \R^{n_{1} \times \cdots \times n_{d}}$ is said to be in Tensor Train (TT) format if there exist $3$-order tensors called TT cores, $\T{X}_{k} \in \R^{r_{k-1} \times n_{k} \times r_{k}}$ with $r_{0} = r_{d} = 1$ such that each entry of $\T{X}$ can be written as the product of the lateral slices
\begin{align*}
    \T{X}[i_{1}, i_{2}, \ldots, i_{k}, \ldots, i_{d}] &= \T{X}_{1}[i_{1}, :] \T{X}_{2}[:, i_{2}, :] \cdots \T{X}_{k}[:, i_{k}, :] \cdots \T{X}_{d}[:, i_{d}].
\end{align*}
Note that $\T{X}_{1} \in \R^{n_{1} \times r_{1}}$ and $\T{X}_{d} \in \R^{r_{d-1} \times n_{d}}$ are matrices. The integers $\{ r_{k} \}_{k = 1}^{d-1}$ are called the TT ranks. Due to the multiplicative nature of this format, this decomposition is not unique. \Cref{fig:tt_entries} illustrates this representation for $d = 4$.
If the vertical unfoldings of the first $d-1$ cores $\{ \v{\T{X}_{k}} \}_{k = 1}^{d-1}$ are matrices with orthonormal columns, then the TT tensor is said to be \textit{left-orthogonal}. If instead the horizontal unfoldings of the last $d-1$ cores $\{ \h{\T{X}_{k}} \}_{k = 2}^{d}$ are matrices with orthonormal rows, then the TT tensor is said to be \textit{right-orthogonal}.

\begin{figure}[pos=!htbp]
    \centering
    \includegraphics[width=0.8\linewidth]{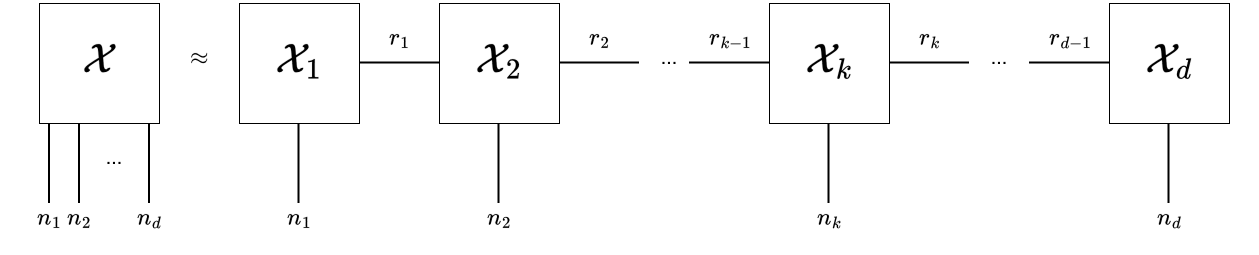}
    \caption{Tensor diagram of a TT tensor}
    \label{fig:tt_factorization}
\end{figure}

Since working with high dimensional objects is often not intuitive, we make use of tensor diagrams. The tensor diagram of a tensor in TT format can be seen in \cref{fig:tt_factorization}. The nodes represent the TT cores with the edges corresponding to their dimensions marked next to them. Contractions between tensors are represented as connected nodes.
In the TT context, we write $\T{X}_{1:k}$ and $\T{X}_{k+1:d}$ to denote the products of the left $k$ and right $d-k$ cores, respectively. Furthermore, $\v{ \T{X}_{1:k} } \in \R^{n_{1}\cdots n_{k} \times r_{k}}$ denotes the mode-$k$ unfolding of $\T{X}_{1:k}$ and $ \h{ \T{X}_{k+1:d} } \in \R^{r_{k} \times n_{k+1}\cdots n_{d}}$ the mode-$1$ unfolding of $\T{X}_{k+1:d}$. Using this notation, we can express the mode-$k$ unfolding of a TT tensor $\T{X}$ using its cores
\begin{align}
    \T{X}_{(1:k)} & = \v{ \T{X}_{1:k} } \h{ \T{X}_{k+1:d} } \label{eq:mode_k_unfolding_tt_1} \\
    & = \left( \Mx{I}_{n_{2}} \kron \cdots \kron \Mx{I}_{n_{k}} \kron \v{\T{X}_{1}} \right)  \cdots \left( \Mx{I}_{n_{k}} \kron \v{\T{X}_{k-1}} \right) \v{\T{X}_{k}} \h{\T{X}_{k+1}} \cdots \nonumber \\
    & \cdots \left( \Mx{I}_{n_{k+1}} \kron \h{\T{X}_{k+2}} \right) \cdots \left( \Mx{I}_{n_{d-1}} \kron \cdots \kron \Mx{I}_{n_{k+1}} \kron \h{\T{X}_{d}} \right) \label{eq:mode_k_unfolding_tt_2}
\end{align}

\paragraph{Methods to compute the TT decomposition}

As in Theorem 2.1 in \cite{oseledets_tensor-train_2011}, if each unfolding of a tensor $\T{X}$ has rank $r_{k}$ for each $k$, then there exists a TT decomposition with TT ranks not higher than $r_{k}$. The proof is constructive and yields an algorithm, TT-SVD \cref{alg:tt_SVD}, to compute the TT factorization of a tensor with either desired accuracy or desired TT ranks leaving left-orthogonal cores. It proceeds by sequentially computing singular value decompositions (SVD's) of tensor unfoldings. The cost of such algorithm is $\bigO{d n^{d + 1}r}$ where $n = \max_{k}\{n_{k}\}$ and $r = \max_{k}\{r_{k}\}$. By desired accuracy, we refer to the relative accuracy obtained from reconstructing the full tensor from its TT factorization. The squared truncation errors add up, truncating each SVD at $\varepsilon/\sqrt{d-1}$ gives overall relative error at most $\varepsilon$.
\begin{algorithm}[!ht]
  \caption{TT-SVD~\cite{oseledets_tensor-train_2011}}
  \label{alg:tt_SVD}
  \renewcommand{\algname}{algTTSVD}
\begin{algorithmic}[1]
    \Require Tensor $\T{X} \in \R^{n_{1} \times n_{2} \times \cdots \times n_{d}}$, tolerance $\varepsilon$ or desired output TT ranks $\{ s_{k} \}$
    \Ensure TT-tensor $\T{X} = [\T{X}_1, \ldots, \T{X}_d]$  with TT-ranks $\{s_{k}\}$ or desired accuracy met
    \Function{[\{$\Mx{X}_{k}$\}]=TT-SVD}{$\T{X}$, $ \varepsilon$ or $\{ s_{k} \}$}
    \State $\delta = \frac{\varepsilon }{ \sqrt{d-1} } \| \T{X} \|_{F}$ \Comment{Local truncation tolerance if $\varepsilon$ given} \alglabel{2}
    \State $r_{0} = r_{d} = 1$ \alglabel{3}
    \State $\Mx{X}_{0} = \reshape{\T{X}}{n_{1} \times n_{2} \cdots n_{d}}$ \alglabel{4}
    \For{$k = 1:(d-1)$} \alglabel{5}
        \State $\Mx{X}_{k} = \reshape{\Mx{X}_{k-1}}{s_{k-1}n_{k} \times n_{k+1} \cdots n_{d}}$ \alglabel{6}
        \State $ [ \Mx{U}_{k}, \Mx{\Sigma}_{k}, \Mx{V}_{k} ] = \svd{ \Mx{X}_{k},  \delta \text{ or } s_{k}}$ \Comment{Truncated SVD} \alglabel{7}
        \State $\T{X}_{k} = \reshape{\Mx{U}_{k}}{s_{k-1} \times n_{k} \times s_{k}}$ \alglabel{8}
        \State $ \Mx{X}_{k} = \Mx{\Sigma}_{k} \Mx{V}_{k}^{T} $ \alglabel{9}
    \EndFor \alglabel{10}
    \State $ \T{X}_{d} = \Mx{X}_{d-1} $ \Comment{Set last core} \alglabel{11}
    \EndFunction
\end{algorithmic}
\end{algorithm}
A drawback of the TT-SVD approach to compute the TT factorization of a tensor $\T{X}$ is that the tensor must be explicitly constructed and stored. One way to overcome this problem is to access only some of the elements of the tensor, which results in the TT-Cross method \cite{dolgov_parallel_2020, savostyanov_fast_2011, savostyanov_quasioptimality_2014}. This technique is best suited when the entries of the tensor can be defined and computed with a function, i.e. $\T{X}[i_{1}, \ldots, i_{d}] = f(x_{1}, \ldots, x_{d})$ for some $x_{i}$. TT-Cross uses heuristics to get a TT approximation up to a desired level of accuracy, usually with inflated TT ranks.

\paragraph{Orthogonalization and rounding} Suppose that we are given a tensor in TT format $\T{X} = [\T{X}_1, \ldots, \T{X}_d]$ and wish to obtain a TT tensor $\T{Y} = [\T{Y}_1, \ldots, \T{Y}_d]$ equivalent to $\T{X}$ but whose cores are left-orthogonal. This is done by a left-to-right sweep of QR factorizations, as in \Cref{alg:orthogonalize_lr}.
\begin{algorithm}[!ht]
  \caption{Orthogonalize-LR}
  \label{alg:orthogonalize_lr}
  \begin{algorithmic}[1]
    \Require TT-tensor $\T{X} = [\T{X}_1, \ldots, \T{X}_d]$ 
    \Ensure TT-tensor $\T{Y} = [\T{Y}_1, \ldots, \T{Y}_d]$  left orthogonal
    \Function{[\{$\T{Y}_{k}$\}]=Orthogonalize-LR}{$\T{X}_{k}$}
    \For{k = 1:(d-1)}
        \State $[\Mx{Q}_{k}, \Mx{R}_{k}] = \qr{ \v{ \T{X}_{k} } }$ \Comment{Tall skinny qr, $\Mx{Q}_{k}$ of size $r_{k-1}n_{k} \times r_{k}$}
        \State $\T{Y}_{k} = \reshape{\Mx{Q}_{k}}{r_{k-1} \times n_{k} \times r_{k}}$ \Comment{Set new orthogonal core}
        \State $\h{ \T{X}_{k+1} } \leftarrow \Mx{R}_{k} \h{ \T{X}_{k+1} }$ \Comment{\say{Sweep} the QR factorization}
    \EndFor
    \State $ \T{Y}_{d} = \T{X}_{d} $ \Comment{Set the last core}
    \EndFunction
\end{algorithmic}
\end{algorithm}
If, instead, one wants to represent $\T{X} = [\T{X}_1, \ldots, \T{X}_d]$ with a right-orthogonal TT tensor, the sweep with QR factorizations is done from right to left. The QR factorization of the transpose of the horizontal unfoldings is computed as $ \h{ \T{X}_{k} } = \Mx{R}_{k}^{T} \Mx{Q}_{k}^{T}$. The orthogonal cores are set as $\h{ \T{Y}_{k} } = \Mx{Q}_{k}^{T}$ and the factor $\Mx{R}_{k}$ is passed to the previous core, $\v{ \T{X}_{k-1} } \leftarrow \v{ \T{X}_{k-1} } \Mx{R}_{k}^{T}$.

Operations on TT tensors (additions, Hadamard products) increase the TT ranks. Hence, a rounding pass is needed to prune such ranks to certain target ranks or to maintain a desired level of accuracy. This results in a two step method which involves a right-to-left orthogonalization sweep followed by a truncation sweep from left to right via truncated SVD factorizations. This process is shown in \Cref{alg:tt_rounding}.
\begin{algorithm}[!ht]
  \caption{TT-Rounding}
  \label{alg:tt_rounding}
  \begin{algorithmic}[1]
    \Require A TT-tensor $\T{X} = [\T{X}_1, \ldots, \T{X}_d]$ with TT-ranks $\{r_k\}$, user-defined threshold $\varepsilon>0$ or target ranks $\{s_{k}\}$
    \Ensure A TT-tensor $\T{Y} = [\T{Y}_1, \ldots, \T{Y}_d]$ with reduced ranks and desired accuracy or target ranks
    \Function{  [\{$\Mx{Y}_{k}$\}] = TT-Rounding}{\{$\Mx{X}_{k}$\}, $\varepsilon$ or $\{s_{k}\}$}
    \State $\T{Y}$ = \textproc{Orthogonalize-RL}($\T{X}$) 
    \State $\delta = \frac{\varepsilon }{ \sqrt{d-1} } \| \T{X} \|_{F}$ \Comment{Local truncation tolerance if $\varepsilon$ given}
    \For{$k = 1$ to $d-1$ }
    \State [ $\v{ \T{Y}_{k} }$, $\Mx{R}_{k}$ ]  $ \leftarrow \qr{ \v{ \T{Y}_{k} } }$
    \State $ [ \Mx{U}_{k}, \Mx{\Sigma}_{k}, \Mx{V}_{k} ] = \svd{ \Mx{R}_{k},  \delta \text{ or } s_{k}}$ \Comment{Truncated SVD}
    \State $\v{ \T{Y}_{k} } \leftarrow \v{ \T{Y}_{k} } \Mx{U}_{k}$
    \State $\h{ \T{Y}_{k+1} } \leftarrow \Mx{\Sigma}_{k} \Mx{V}_{k}^{T} \h{ \T{Y}_{k+1} }$ 
    \EndFor
    \EndFunction
\end{algorithmic}
\end{algorithm}

\subsection{Randomized Matrix Algorithms}
\label{ssec:randomized_matrix_algorithms}
Before introducing randomized techniques in the TT context, we discuss some randomized low-rank matrix approximation techniques. We focus on the randomized range finder and its adaptive version, since they are building blocks for our methods.

\paragraph{Randomized Range Finder}
The range finder problem consists of finding a subspace that approximately captures the action of a matrix. Stating the rank of the approximation beforehand yields a fixed-rank randomized range finder, while setting a tolerance $\varepsilon$ for the approximation results in the adaptive randomized range finder.

In the fixed-rank setting, $\Mx{Q} \in \R^{m \times \ell}$ is built with orthonormal columns and whose range approximately aligns with the dominant left singular vectors of the input matrix $\Mx{X} \in \R^{m \times n}$. It works by first drawing a random matrix $\Mx{ \Omega } \in \R^{n \times \ell}$. A variety of distributions can be used, in this work we use Gaussian random matrices, i.e. their entries are i.i.d. standard normal random variables. After drawing such random matrix, the product $\Mx{S} = 1/\sqrt{\ell} \Mx{X} \Mx{ \Omega }$ is formed. Then the QR factorization of such product is computed, $\Mx{S} = \Mx{Q} \Mx{R}$. If the true rank of $\Mx{X}$ is at most $\ell $ or the singular values decay quickly past the $\ell$-th singular value, then the range of $\Mx{Q}$ approximates the range of $\Mx{X}$ in the sense that $\Mx{X} \approx \Mx{Q} \Mx{Q}^{T} \Mx{X}$. In the original randomized range finder algorithm in \cite{martinsson2020randomized} the target rank of the approximation is $r$ and an oversampling parameter $p$ is chosen such that $\ell = r + p$. 

If the desired tolerance $\varepsilon$ is set instead, then the task involves not only finding an orthogonal basis for the range of $\Mx{X}$ but also estimating its numerical rank. The adaptive version of the randomized range finder can be seen in \Cref{alg:adap_rand_range_finder}. Here, \ref{algRRF:2}-\ref{algRRF:4} are the same as the fixed-rank randomized range finder. If the approximation error $\| \Mx{X} - \Mx{Q} \Mx{Q}^{T} \Mx{X} \|_{F}$ is larger than the tolerance, then the basis needs to be expanded. To expand the basis, \ref{algRRF:7}-\ref{algRRF:8} sketch the part in which the range of $\Mx{X}$ was not captured by $\Mx{Q}$. We compute an orthonormal basis of such a subspace and append the new vectors to the previously calculated ones, \ref{algRRF:9}-\ref{algRRF:10}. This process is iterated until the tolerance is reached.
\begin{algorithm}[!ht]
  \caption{Adaptive Randomized Range Finder~\cite{martinsson2020randomized}}
  \label{alg:adap_rand_range_finder}
  \renewcommand{\algname}{algRRF}
\begin{algorithmic}[1]
    \Require Target matrix $\Mx{X} \in \R^{m \times n}$, tolerance $\varepsilon$ and block size $\ell$
    \Ensure $\|\Mx{X} - \Mx{Q} \Mx{Q}^T \Mx{X}||_F \leq \varepsilon$
    \Function{$\Mx{Q}$=RandRangeFinder}{$\Mx{X}$, $\varepsilon$, $\ell$} \alglabel{1}
    \State Select a Gaussian matrix $\Mx{\Omega} \in \R^{n \times \ell}$ \alglabel{2}
    \State $\Mx{S} = 1/\sqrt{\ell} \Mx{X} \Mx{\Omega}$ \alglabel{3}
    \State $[\Mx{Q},\sim] = \texttt{QR}(\Mx{S})$ \Comment{reduced QR decomposition} \alglabel{4}
    \While {$\|\Mx{X} - \Mx{Q} \Mx{Q}^T \Mx{X}\|_F > \varepsilon$} \alglabel{5}
    \State Select a Gaussian matrix $\Mx{\Omega} \in \R^{n \times \ell}$ \alglabel{6}
    \State $\Mx{S} = 1/\sqrt{\ell} \Mx{X} \Mx{\Omega}$ \alglabel{7}
    \State $\Mx{S} \leftarrow \Mx{S} - \Mx{Q}  \Mx{Q}^T\Mx{S}$ \alglabel{8}
    \State $[\Tilde{\Mx{Q}}, \sim] = \texttt{QR}(\Mx{S})$ \Comment{reduced QR decomposition} \alglabel{9}
    \State $\Mx{Q} \leftarrow \bmat{\Mx{Q} & \Tilde{\Mx{Q}}}$ \Comment{add new directions to the basis} \alglabel{10}
    \EndWhile
    \EndFunction
\end{algorithmic}

\end{algorithm}

\subsection{KRP Products and Tensor Train Sketching}
\label{ssec:krp_products_and_tensor_train_sketching}
Sketching $\Mx{X}$ with a dense Gaussian matrix $\Mx{\Omega}$ is expensive and does not exploit the structure of $\Mx{X}$. In recent years there has been a surge in structured sketching strategies: from sketching matrices using fast FFT-like multiplication \cite{boutsidis_improved_2013, chenakkod_optimal_2024, tropp_improved_2011}, block sparse random matrices \cite{camano2025faster}, TT tensors whose cores have Gaussian i.i.d. entries \cite{al2023randomized}, and more recently sketching using KRP structures \cite{bujanovic_subspace_2025, camano2025faster, cazeaux_linear-scaling_2026, daas_adaptive_2025, saibaba2025improved}. We focus on sketching techniques involving KRP products and Gaussian TT tensors since this is the strategy we follow.

Using random KRP structured matrices for sketching offers advantages such as fewer random numbers to generate and fast sketching techniques \cite{camano2025faster, daas_adaptive_2025}. Such sketching constructions have been shown to have promising experimental results, yet the sketching dimension $\ell$ needed in range finder type of methods depends exponentially on the order of the tensor, $d$ \cite{bujanovic_subspace_2025, camano2025faster, saibaba2025improved}. 

\paragraph{TT Sketching with KRP}
Suppose $\T{X}$ is a left-orthogonal TT tensor. To approximate the range of any mode-$k$ unfolding, $\T{X}_{(1:k)}$, we can apply a range finder strategy only to $\h{ \T{X}_{k+1:d} }$, since $\v{ \T{X}_{1:k} }$ has orthonormal columns. To do this, we need to sketch $\h{ \T{X}_{k+1:d} }$ from the right, i.e. form $\Mx{M}_{k} = \h{ \T{X}_{k:d} } \Mx{ \hat{ \Omega } }^{k}$ for some random matrix $\Mx{ \hat{ \Omega } }^{k}$. We can compute such sketching matrices iteratively if we enforce a KRP structure on this random matrix: $\Mx{\hat{\Omega}}^{k} = \Mx{\Omega}^{d} \kr \Mx{\Omega}^{d-1} \kr \cdots \kr \Mx{\Omega}^{k}$, where $\Mx{\Omega}^{k} \in \R^{ n_{k} \times \ell }$ are Gaussian matrices and $\ell \geq \max\{r_{k}\}_{k = 1}^{d-1}$. As explained in \cite{daas_adaptive_2025}, $\Mx{M}_{k}$ can be efficiently computed using KRP Partial Contractions in \Cref{alg:krp_partial_contractions_rl}. Another advantage of such algorithm is that it can be stopped at any core, it does not need to compute all $d-1$ sketches.
\begin{algorithm}[!ht]
  \caption{Partial-Contractions-KRP~\cite{daas_adaptive_2025}}
  \label{alg:krp_partial_contractions_rl}
  \renewcommand{\algname}{algPartCont}
\begin{algorithmic}[1]
    \Require A TT-tensor $\T{X} = [\T{X}_1, \ldots, \T{X}_{d}]$ with TT-ranks $\{r_k\}$ and random matrices $\Mx{\Omega}^{t}, \ldots, \Mx{\Omega}^{d}$ where $\Mx{\Omega}^{k} \in \Mx{R}^{n_k \times \ell}$ for $k \in \{t, \ldots, d\}$
    \Ensure Matrices $\Mx{M}_{k} \in \mathbb{R}^{r_{k-1} \times \ell}$ for $k \in \{t, \ldots, d\}$ 
    \Function{[\{$\Mx{M}_{k}$\}]=Partial-Contractions-KRP}{$\T{X}$, $[\Mx{\Omega}^{t}, \ldots, \Mx{\Omega}^{d}]$} \alglabel{1}
    \State $\Mx{M}_{d}$ = $\h{\T{X}_{d}} \Mx{\Omega}^{d}$ \Comment{$\Mx{M}_{d}$ is $r_{d-1} \times \ell$ matrix} \alglabel{2}
    \For{$k=d-1$ to $t$ } \alglabel{3}
    \State $\Mx{M}_{k}$ =$\h{\T{X}_{k}}\left[\Mx{M}_{k+1} \odot \Mx{\Omega}^{k}\right]$ \Comment{$\Mx{M}_{k}$ is $r_{k-1} \times \ell$ matrix} \alglabel{4}
    \EndFor
    \EndFunction
\end{algorithmic}
\end{algorithm}
\paragraph{Computational cost} Let $n_{k} = n$ and $r_{k} = r$, then following \cite{daas_adaptive_2025}, the total computational cost of \cref{alg:krp_partial_contractions_rl} is $C_{PartCont} = 2(d - 2) n r^{2}\ell$.

A key advantage of KRP sketches is that they can be enlarged adaptively. If a higher sketching dimension $\ell$ is needed, we use the KRP Partial Contractions algorithm with new random matrices to get new sketching matrices $\Mx{\hat{M}}_{k} \in \R^{r_{k-1} \times \ell}$. Then we append these new sketches to the previously computed ones to double the sketching dimension, $\Mx{M}_{k}^{\text{new}} = \begin{bmatrix} \Mx{M}_{k} & \Mx{\hat{M}}_{k} \end{bmatrix}$. We can increase the sketching dimension by any amount by drawing the random matrices $\Mx{\Omega}^{k}$ with the desired dimensions.

\subsection{Existing Streaming TT Algorithms}
\label{ssec:existing_streaming_tt_algorithms}
We now discuss existing approaches to solve the incremental tensor problem. We focus on TT based methods and especially the Tensor Train Incremental Core Expansion (TT-ICE) method.

The TT-FOA algorithm \cite{thanh_foa_2021} uses an optimization approach to update the TT factorization after a new slice arrives. It is a two step method: first the last column of the last TT core is approximated using a sketched regularized least-squares problem, then it updates the remaining TT cores in parallel using an alternating minimization strategy. TT-FOA is a fixed-rank algorithm, it projects the new incoming tensor onto the existing basis, but never expands the basis and does not preserve orthogonality along the cores. A variant for data with missing entries is proposed in \cite{le_missingdata_2024}.

The Incremental Tensor Train Decomposition (ITTD) \cite{liu_itt_2021} handles growth along any mode of a tensor $\T{X}$. Initially the TT decomposition of the incoming tensor $\T{Y}$ is computed, then both the original and incoming tensors, $\T{X}, \T{Y}$ are padded with zeros along specific modes. Afterwards both padded versions are added using TT addition, which increases the ranks. Finally a compression sweep via TT rounding is necessary to keep the TT ranks from growing. The relative error produced by ITTD is determined by the TT-SVD error but can accumulate across multiple increments.

\paragraph{Tensor Train Incremental Core Expansion}

Given a left-orthogonal TT tensor $\T{X}$ and a new incoming tensor $\T{Y}$ not in TT format, the Tensor Train Incremental Core Expansion (TT-ICE) algorithm introduced in \cite{aksoy_incremental_2024} incrementally updates the cores $\{\T{X}_{k}\}_{k = 1}^{d}$ to yield a TT approximation of the accumulation tensor. The concatenation is done along the last mode but modifications to the algorithm can be made in such a way that the concatenation is done at any other mode. 

Let $\T{X}$ be a left-orthogonal TT tensor. Then, following \cref{eq:mode_k_unfolding_tt_1} we can write its mode-$(d-1)$ unfolding as $\T{X}_{(1:d-1)} = \v{ \T{X}_{1:d-1} } \h{ \T{X}_{d} }$. Since its first $d-1$ cores are orthogonal matrices then $\v{ \T{X}_{1:d-1} } \in \R^{n_{1}\cdots n_{d-1} \times r_{d-1}}$ is a tall and skinny matrix with orthonormal columns. Such matrix is an orthogonal basis for the column space of $\T{X}_{(1:d-1)}$. The problem of concatenating a new tensor $\T{Y}$ to the TT tensor $\T{X}$ can be translated to concatenating the mode-$(d-1)$ unfolding of $\T{Y}$ to the mode-$(d-1)$ unfolding of $\T{X}$, i.e. adding more columns to the mode-$(d-1)$ unfolding of $\T{X}$. The question now can be phrased as: is $\v{ \T{X}_{1:d-1} }$ still a good basis for the accumulation? 

TT-ICE expands the basis $\v{ \T{X}_{1:d-1} }$ by incrementally expanding $\{ \v{\T{X}_{k}} \}_{k=1}^{d-1}$ in a block Gram-Schmidt fashion. This can be seen in \ref{algTTICE:3} and \ref{algTTICE:10} of \cref{alg:tt_ice} where the projection residual is computed which is the part of $\Mx{Y}_{k}$ orthogonal to the subspace spanned by the previously computed TT cores. Then via SVD, \ref{algTTICE:6} and \ref{algTTICE:12}, a low rank approximation to such residual is calculated with either a desired rank or a desired accuracy. The new orthogonal set of columns is then appended to the previously computed ones in \ref{algTTICE:7} and \ref{algTTICE:13}. Matrices are padded with zeros to keep the cores compatible.
\begin{algorithm}[!ht]
  \caption{TT-ICE: Tensor Train Incremental Core Expansion~\cite{aksoy_incremental_2024}}
  \label{alg:tt_ice}
  \renewcommand{\algname}{algTTICE}
\begin{algorithmic}[1]
    \Require Left-orthogonal TT-tensor $\T{X} = [\T{X}_1, \ldots, \T{X}_d]$ with TT-ranks $\{r_k\}$ and modes $\{n_{k}\}$, new incoming tensor $\T{Y} \in \R^{n_{1} \times \cdots \times n_{d-1} \times \hat{n}_{d}}$, tolerance $\varepsilon$ (local threshold $\delta = \varepsilon \| \T{Y} \|_{F} / \sqrt{d-1}$) or desired output TT-ranks $\{ s_{k} \}$ with $s_{k} \geq r_{k}$
    \Ensure Accumulation TT-tensor $\T{Z} = [\T{Z}_1, \ldots, \T{Z}_d]$ with left-orthogonal cores $\T{Z}_{1}, \ldots, \T{Z}_{d-1}$, TT-ranks $\{s_k\}$, and, if $\varepsilon$ is given, $\| \T{Z} - \T{Z}^{\text{true}} \|_{F} \leq \varepsilon \| \T{Y} \|_{F} \leq \varepsilon \| \T{Z}^{\text{true}} \|_{F}$ in exact arithmetic
    \Function{[\{$\T{Z}_{k}$\}]=TT-ICE}{$\T{X}$, $\T{Y}$, $\varepsilon$ or $\{ s_{k} \}$}
    \State $\Mx{Y}_{1} = \reshape{ \T{Y}}{ n_{1} \times n_{2} \cdots n_{d-1} \hat{n}_{d} }$ \alglabel{2}
    \State $ \Mx{R}_{1} = \left( \Mx{I} - \v{\T{X}_{1}} \v{\T{X}_{1}}^{T} \right) \Mx{Y}_{1} $ \Comment{Part of $\Mx{Y}_{1}$ not captured by $\v{\T{X}_{1}}$} \alglabel{3}
    \State $ \Mx{U}_{1}^{\text{pad}} = \v{\T{X}_{1}}$ \Comment{$n_{1} \times r_{1}$, orthonormal columns} \alglabel{4}
    \For{$k = 1$ to $d-2$}
        \State $ [ \Mx{U}_{k}, \Mx{\Sigma}_{k}, \Mx{V}_{k} ] = \svd{ \Mx{R}_{k},  \delta \text{ or } s_{k} - r_{k}}$ \Comment{Truncated SVD, sets $s_{k}$ if $\varepsilon$ given} \alglabel{6}
        \State $ \v{ \T{Z}_{k} } = \begin{bmatrix} \Mx{U}_{k}^{\text{pad}} &  \Mx{U}_{k} \end{bmatrix} $ \Comment{Expand the basis, $s_{k-1}n_{k} \times s_{k}$} \alglabel{7}
        \State $ \Mx{U}_{k+1}^{\text{pad}} = \reshape{ \begin{bmatrix}
            \h{ \T{X}_{k+1} } \\ \Mx{0}_{(s_{k} - r_{k}) \times n_{k+1}r_{k+1}}
        \end{bmatrix} }{ s_{k} n_{k+1} \times r_{k+1} }$ \Comment{Zero-pad next core to left rank $s_{k}$} \alglabel{8}
        \State $ \Mx{Y}_{k+1} = \reshape{ \v{ \T{Z}_{k} }^{T} \Mx{Y}_{k} }{ s_{k} n_{k+1} \times n_{k+2} \cdots n_{d-1} \hat{n}_{d} } $ \Comment{Project onto the new basis} \alglabel{9}
        \State $ \Mx{R}_{k+1} = \left( \Mx{I} - \Mx{U}_{k+1}^{\text{pad}} (\Mx{U}_{k+1}^{\text{pad}})^{T} \right) \Mx{Y}_{k+1}$ \Comment{Compute new residual} \alglabel{10}
    \EndFor
    \State $ [ \Mx{U}_{d-1}, \Mx{\Sigma}_{d-1}, \Mx{V}_{d-1} ] = \svd{ \Mx{R}_{d-1},  \delta \text{ or } s_{d-1} - r_{d-1}}$ \alglabel{12}
    \State $ \v{ \T{Z}_{d-1} } = \begin{bmatrix} \Mx{U}_{d-1}^{\text{pad}} &  \Mx{U}_{d-1} \end{bmatrix} $ \Comment{Expand the basis} \alglabel{13}
    \State $ \Mx{Y}_{d} = \v{ \T{Z}_{d-1} }^{T} \Mx{Y}_{d-1}$ \Comment{Coordinates of new data, $s_{d-1} \times \hat{n}_{d}$} \alglabel{14}
    \State $ \h{ \T{Z}_{d} } = \begin{bmatrix} \begin{bmatrix} \h{\T{X}_{d}} \\ \Mx{0}_{(s_{d-1} - r_{d-1}) \times n_{d}} \end{bmatrix} &  \Mx{Y}_{d} \end{bmatrix} $ \Comment{Pad old last core, append new data} \alglabel{15}
    \EndFunction
\end{algorithmic}

\end{algorithm}

\paragraph{Computational cost} Letting $n_{k} = n$, $s_{k} = s$, and $r_{k} = r$, the computational cost of \cref{alg:tt_ice} is $C_{ICE} = 2n^{d}(2r + 3(s -r) ) + \bigO{n^{d+1}}$.

\subsection{Dynamic Mode Decomposition}
\label{ssec:dynamic_mode_decomposition} We now introduce our main application, Dynamic Mode Decomposition (DMD) with its streaming and tensor train variants. Originally introduced by Schmid and Sesterhenn \cite{2008APS..DFD.MR007S}, DMD is a data-driven tool for analyzing complex dynamical systems by extracting underlying structures, reducing the system to its dominant features. Given snapshots $x_{i} = G(x_{i-1})$ of the dynamical system $dx/dt = F(x(t)), x(t_{0}) = x_{0}$ at various time steps, classic DMD methods first flatten each snapshot into a vector such that the whole data set can be stored as a matrix. The state of the system might not be accessible, instead we have observables, making DMD ideal for applications such as plasma physics \cite{natsume_application_2020}, neuroscience \cite{peterson_review_2025}, and fluid dynamics \cite{schmid_dynamic_2010, schmid_applications_2011}.

Given snapshots $\{ x^{(i)} \}_{i = 1}^{n+1}$, DMD first builds the two matrices $\Mx{X} = \begin{bmatrix} x^{(1)} & \cdots & x^{(n)} \end{bmatrix}$ and $\Mx{Y} = \begin{bmatrix} x^{(2)} & \cdots & x^{(n+1)} \end{bmatrix} = \begin{bmatrix} y^{(1)} & \cdots & y^{(n)} \end{bmatrix}$. In general, it is not possible to construct an exact solution for general nonlinear dynamics, so this procedure constructs a proxy in which the true dynamical system is approximated locally by a linear dynamical system of the form $dx/dt = \Mx{A}x$. The solution of this simplified problem involves the matrix exponential, $x(t_{0} + t) = e^{t\Mx{A}}x(t_{0})$. If $\Mx{A} \in \R^{m \times m}$ is diagonalizable with eigenpairs $\{(\lambda_{j}, w_{j})\}_{j = 1}^{m}$ then the solution is a Fourier like expansion
\begin{align*}
    x(t_{0} + t) &= e^{t \Mx{A}} x(t_{0}) = \Mx{W} \diag{[e^{t \lambda_{1}} , \dots, e^{t \lambda_{m}}]} \underbrace{\Mx{W}^{-1} x(t_{0})}_{y = [y_{1}, \dots, y_{m}]^{T}} = w_{1} e^{t \lambda_{1}} y_{1} + \ldots + w_{m} e^{t \lambda_{m}} y_{m}.
\end{align*}
where $y$ represents the vector of coordinates of $x(t_{0})$ in the eigenvector basis. To approximate $\Mx{A}$ we linearly map $\Mx{X}$ into $\Mx{Y}$, $\Mx{A} \approx \Mx{Y} \Mx{X}^{\dagger}$. Schmid's DMD uses a low-rank approximation by truncating the SVD of $\Mx{X}$ to a desired rank $r$, $\Mx{X} \approx \Mx{U}_{r} \Mx{\Sigma}_{r} \Mx{V}^{T}_{r}$. The Rayleigh quotient can be computed as $\Mx{S}_{r} = \Mx{U}_{r}^{T} \Mx{A} \Mx{U}_{r} \approx \Mx{U}_{r}^{T} \Mx{Y} \Mx{V}_{r} \Mx{\Sigma}_{r}^{-1}$ to avoid computing $\Mx{A}$ explicitly, which can be ill-conditioned and prohibitively large. We can compute the DMD modes directly from $\Mx{S}_{r}$. The original DMD algorithm is presented in \cref{alg:DMDSchmid}. The DMD residual used as a correctness measure is computed as $\|r_{j}\|_{2} = \| \Mx{A} z_{j} - \lambda_{j}z_{j}\|_{2}$, where $z_{j}$ is the $j$-th column of $\Mx{Z}_{r}$ and $\lambda_{j} = \Lambda_{r}(j,j)$ from \cref{alg:DMDSchmid}.
\begin{algorithm}[!ht]
  \caption{Schmid's DMD \cite{schmid_dynamic_2010}}
  \label{alg:DMDSchmid}
  \renewcommand{\algname}{algDMDSchmid}
\begin{algorithmic}[1]
    \Require $\Mx{X}, \Mx{Y} \in \R^{m \times n}$ snapshot matrices, $r$ 
    \Ensure $\Mx{Z}_{r}, \Mx{\Lambda}_{r}$ top $r$ DMD modes
    \Function{$[\Mx{Z}, \Mx{\Lambda}]$=DMD-Schmid}{$\Mx{X}, \Mx{Y}, r$} \alglabel{1}
    \State $[ \Mx{U}_{r}, \Mx{\Sigma}_{r}, \Mx{V}_{r} ] = \svd{ \Mx{X}, r }$ \Comment{Truncated SVD} \alglabel{2}
    \State $\Mx{S}_{r} = \left( \left( \Mx{U}^{T}_{r} \Mx{Y} \right) \Mx{V}_{r} \right) \Mx{\Sigma}_{r}^{-1}$ \alglabel{3}
    \State $[\Mx{W}_{r}, \Mx{\Lambda}_{r}] = \eig{ \Mx{S}_{r} }$ \alglabel{4}
    \State $\Mx{Z}_{r} = \Mx{U}_{r} \Mx{W}_{r}$ \Comment{Top $r$ DMD modes} \alglabel{5}
    \EndFunction
\end{algorithmic}
\end{algorithm}

For high dimensional data, processing snapshots by batches could be the only option available. In other scenarios, the snapshots are obtained via physical experiments and thus only available one at a time. A streaming version of DMD is then preferred in such scenarios. First introduced in \cite{hemati_dynamic_2014}, their direct incremental update is equivalent to batch DMD. Instead of using the SVD factorization of $\Mx{X}$, they consider $\Mx{Q}_{\Mx{X}}$ and $\Mx{Q}_{\Mx{Y}}$ as (possibly rank revealing) basis for $\Mx{X}$ and $\Mx{Y}$ respectively with $\Mx{X} \approx \Mx{Q}_{\Mx{X}} \Mx{\tilde{X}}$ and $\Mx{Y} \approx \Mx{Q}_{\Mx{Y}} \Mx{\tilde{Y}}$. Since $\Mx{X}^{\dagger} = \Mx{X}^{T}( \Mx{X} \Mx{X}^{T})^{\dagger}$, the Rayleigh quotient is alternatively written as $\Mx{S} = \Mx{Q}_{\Mx{X}}^{T} \Mx{Q}_{\Mx{Y}} \Mx{\tilde{Y}} \Mx{\tilde{X}}^{T} ( \Mx{\tilde{X}} \Mx{\tilde{X}}^{T} )^{\dagger} $. Using these formulations, adding a new snapshot implies expanding the basis $\Mx{Q}_{\Mx{X}}$, $\Mx{Q}_{\Mx{Y}}$, computing a rank one update to both $ \Mx{\tilde{Y}} \Mx{\tilde{X}}^{T} = \sum_{i = 1}^{n} \tilde{y}^{(i)} \tilde{x}^{(i)T}$ and $ \Mx{\tilde{X}} \Mx{\tilde{X}}^{T} = \sum_{i = 1}^{n} \tilde{x}^{(i)} \tilde{x}^{(i)T}$, and zero padding when necessary. Note that in \cite{hemati_dynamic_2014}, $\Mx{S}$ is not computed every time a new snapshot is obtained, only the individual factors $\Mx{Q}_{\Mx{X}}$, $\Mx{Q}_{\Mx{Y}}$, $\Mx{\tilde{Y}} \Mx{\tilde{X}}^{T}$, $\Mx{\tilde{X}} \Mx{\tilde{X}}^{T}$ are updated. 

The efficient streaming DMD algorithm, developed in \cite{kale_efficient_2025}, uses only one basis $\Mx{Q}$ for both $\Mx{X}$ and $\Mx{Y}$. This gives a constant factor reduction in cost and memory without losing accuracy. A single basis approach is also used in \cite{drmac_new_2026} but it treats the case in which the range of $\Mx{X}$ is strictly contained in the range of $\Mx{Q}$, requiring the test space to shrink. Additionally, $\Mx{\tilde{X}} \Mx{\tilde{X}}^{T}$ is replaced by a triangular matrix updated using Givens rotations to avoid issues arising from the condition number of the Gram matrix, $\kappa^{2}(\Mx{\tilde{X}})$. 

When the data is high dimensional, flattening the snapshots and operating with huge matrices becomes a computational bottleneck. The Tensor Train DMD (TT-DMD) method, introduced by Klus, Gelß, Peitz, and Schütte \cite{klus_tensor-based_2018} tackles such problem. The TT-DMD method admits tensor structured data and operations with its compressed TT representation instead, taking advantage of efficient TT operations on smaller cores. Let the snapshots be $d-1$ dimensional tensors, $\T{X}^{(i)} \in \R^{n_{1} \times \cdots \times n_{d-1}}$. For $n_{d}+1$ snapshots, the accumulation tensors are $\T{X}, \T{Y} \in \R^{n_{1} \times \cdots \times n_{d-1} \times n_{d}}$. Assume $\T{X}$ and $\T{Y}$ are in TT format, we can write the SVD of its flattening $\Mx{X} = \reshape{\T{X}}{n_{1}\cdots n_{d-1} \times n_{d}}$ by first left orthogonalizing the first $d-2$ cores, right orthogonalizing the last core, and then computing the SVD of the vertical unfolding of its $(d-1)$-th core,
\begin{align*}
    \T{X}_{(1:(d-1))} &= \underbrace{\left( \Mx{I}_{n_{2}} \kron \cdots \kron \v{\T{X}_{1}} \right)  \cdots \left( \Mx{I}_{n_{d-1}} \kron \v{\T{X}_{d-2}} \right) \Mx{U}_{d-1}}_{\Mx{U}}  \Mx{\Sigma} \underbrace{\Mx{V}^{T}_{d-1} \h{\T{X}_{d}} }_{\Mx{V}^{T}}.
\end{align*}
We can similarly write the SVD rank-k truncation. Forming the Rayleigh quotient in \ref{algDMDSchmid:3} of \cref{alg:DMDSchmid} is then a series of contractions from the TT cores of $\T{Y}$ with the ones of $\T{X}$ expressed in the SVD format. Computing the eigenvalue decomposition of the small matrix $\Mx{S}_{k} \in \R^{r_{d-1} \times r_{d-1}}$ is efficient. Assembling the DMD modes as in \ref{algDMDSchmid:5} of \cref{alg:DMDSchmid} consists of using the TT factorization of $\T{X}$ but substituting the last core with the eigenvectors $\Mx{W}_{k}$. In the streaming setting, we also consider just one basis as our randomized TT incremental methods update this single basis as new snapshots are received. After updating the basis, the streaming TT algorithm proceeds similarly to the TT DMD algorithm.

\section{Randomized Incremental Tensor Train Decomposition}
\label{sec:randomized_incremental_tensor_train_decomposition}

In this section, we propose a fixed-rank (\Cref{alg:randomized_tt_incremental_decomposition_fixed_ranks}) and an adaptive (\Cref{alg:randomized_tt_incremental_decomposition_adaptive}) randomized algorithms for incremental TT decomposition. Following the idea of TT-ICE of sequentially updating the TT cores, we introduce sketching with KRP to not only expand the basis but also consider different vectors in such a basis. This allows the TT ranks to be lower, and hence the algorithms to be faster. 

\subsection{Partial Contractions on Full Tensors}
\label{subsec:partial_contractions_on_full_tensors}

At each step $k$ of both algorithms, we update the TT cores of $\T{X}$ by using a randomized range finder strategy. To do so, we need to sketch the trailing tensors of both $\T{X}$ and $\T{Y}$. Sketching the trailing tensor of $\T{X}$ can be done with \Cref{alg:krp_partial_contractions_rl}. The structured random tensors used to sketch the unfoldings of $\T{Y}$ can also be TTStack sketches as defined in \cite{cazeaux_linear-scaling_2026}. For simplicity, we use KRP, which is a particular instance of TTStack.

For $\T{Y}$ we need sketches of its mode-$(k-1)$ unfoldings, $\Mx{N}_{k} = \T{Y}_{(1:(k-1))}\Mx{ \hat{\Omega}}^{k} \in \R^{n_{1}\cdots n_{k-1} \times \ell }$. Following our KRP approach, such sketches should be $\Mx{N}_{k} = \T{Y}_{(1:(k-1))}( \Mx{\Omega}^{d} \kr \cdots \kr  \Mx{\Omega}^{k} )$ which can be seen as the mode-$(k-1)$ unfolding of a tensor $\T{N}_{k} \in \R^{n_{1} \times \cdots \times n_{k-1} \times \ell}$. Using this notation, we introduce a new partial contractions like algorithm to sketch a tensor $\T{Y}$ not in TT format, shown in \Cref{alg:krp_partial_contractions_full_tensor}. Similarly to \Cref{alg:krp_partial_contractions_rl}, this algorithm can be stopped at any core, it does not have to calculate all $\Mx{N}_{k}$ down to $2$.

\begin{algorithm}[!ht]
  \caption{KRP Partial Contractions Full Tensor}
  \label{alg:krp_partial_contractions_full_tensor}
  \renewcommand{\algname}{algPartContFull}
\begin{algorithmic}[1]
    \Require Incoming tensor $\T{Y} \in \R^{n_{1} \times n_{2} \times \cdots \times \hat{n}_{d}}$ not in TT format, sketching matrices $\Mx{\Omega}_{2}^{d} \in \R^{\hat{n}_{d} \times \ell}$, $\Mx{\Omega}^{k} \in \R^{n_{k} \times \ell}$
    \Ensure Sketching tensors $\T{N}_{k} \in \R^{n_{1} \times n_{2} \times \cdots \times n_{k-1} \times \ell}$ of the unfoldings of $\T{Y}$.
    \Function{[$\{\T{N}_{k} \}_{k = 2}^{d}$]=Partial-Contractions-Full-KRP }{$\T{Y}, \Mx{\Omega}_{2}^{d}, \Mx{\Omega}^{k}$} \alglabel{1}
    \State $\Mx{Y}_{d-1} = \reshape{\T{Y}}{ n_{1}n_{2} \cdots n_{d-1} \times \hat{n}_{d} }$ \Comment{First reshape} \alglabel{2}
    \State $\Mx{N}_{d} = \Mx{Y}_{d-1} \Mx{\Omega}_{2}^{d}$ \Comment{ First sketching tensor $\T{N}_{d} \in \R^{n_{1} \times \cdots \times n_{d-1} \times \ell }$ } \alglabel{3}
    \For{$k = d-1$ to $2$} \alglabel{4}
    \State $\Mx{N}_{k} = \reshape{\T{N}_{k+1}}{n_{1} \cdots n_{k-1} \times n_{k} \ell} \underbrace{ ( I_{\ell} \kr \Mx{\Omega}^{k} ) }_{n_{k}\ell \times \ell}$ \Comment{$\Mx{N}_{k} \in \R^{n_{1} \cdots n_{k-1} \times \ell}$} \alglabel{5}
    \EndFor
    \EndFunction
\end{algorithmic}
\end{algorithm}

\begin{figure}[pos=!htbp]
    \centering
    \includegraphics[width=0.8\linewidth]{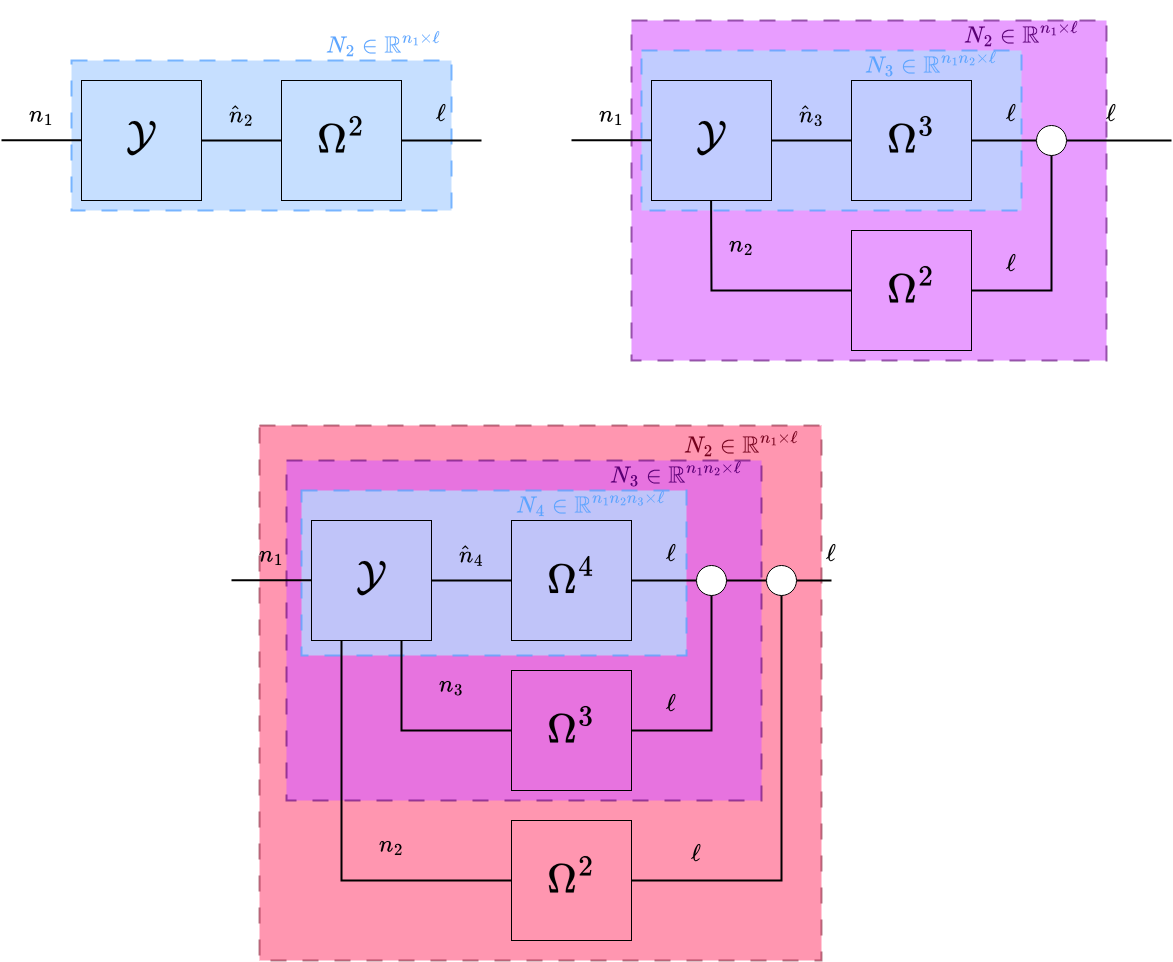}
    \caption{Examples of sketching tensors from \Cref{alg:krp_partial_contractions_full_tensor}, top left for $d = 2$, top right for $d = 3$, bottom with $d = 4$. White circles represent the KRP operations.}
    \label{fig:partial_contractions_full}
\end{figure}

Showing why \ref{algPartContFull:5} of \Cref{alg:krp_partial_contractions_full_tensor} computes $\Mx{N}_{k}$ correctly can be done via direct calculation. A visual representation of these sketching matrices can be seen in \cref{fig:partial_contractions_full}, where white circles represent the KRP operations.

\paragraph{Computational cost} Letting $n_{k} = n$, the cost of \ref{algPartContFull:3} in \cref{alg:krp_partial_contractions_full_tensor} is $2n^{d}\ell$. At step $k$, \ref{algPartContFull:5} in such algorithm has a computational cost of $2n^{k}\ell$. Thus the cost of the whole algorithm is $C_{PartContFull} \leq 2 \ell \frac{n^{d+1}}{n - 1}$. The storage requirement is then $S_{PartContFull} \leq \ell \frac{n^{d}}{n-1}$. This means the stored sketches occupy $\ell/(n-1) | \mathcal{Y}|$. Note that $(\Mx{I} \krp \Mx{\Omega}^{k})$ is applied without being formed, otherwise the cost is $\times \ell$ higher.
 
\subsection{Fixed-rank Algorithm}
\label{ssec:fixed_rank_algorithm}

We now explain our fixed-rank algorithm. In our setting, $\T{X}$ is the original TT tensor, $\T{Y}$ is the new incoming tensor, and $\T{Z}$ is the accumulation tensor. Our target ranks for the accumulation tensor are $\{ s_{k} \}_{k =1}^{d-1}$. We sketch with KRP products of Gaussian matrices, $\Mx{ \hat{\Omega} }^{k} = \Mx{\Omega}^{d} \kr \cdots \kr \Mx{\Omega}^{k}$, where $\Mx{\Omega}^{i} \in \R^{n_{i} \times \ell}$ is a Gaussian matrix and $\ell \geq \max_{k}\{ s_{k} \}$. 

For the first mode, we consider the mode-$1$ unfoldings of both $\T{X}$ and $\T{Y}$, $\v{\T{X}_{1}}\h{\T{X}_{2:d}}$ and $\T{Y}_{(1:1)}$. Similarly to TT-ICE we ask whether $\v{\T{X}_{1}}$ is a good basis for both $\v{\T{X}_{1}}\h{\T{X}_{2:d}}$ and $\T{Y}_{(1:1)}$. Instead of adding more columns to $\v{\T{X}_{1}}$, we apply the randomized range finder algorithm to the $n_{1} \times (n_{2}\cdots n_{d} + n_{2}\cdots \hat{n}_{d})$ matrix $\Mx{C}_{1} = \begin{bmatrix} \v{\T{X}_{1}}\h{\T{X}_{2:d}} & \T{Y}_{(1:1)}\end{bmatrix}$. We sketch with $\Mx{ \hat{\Omega} }^{2} = \Mx{\Omega}^{d} \kr \cdots \kr \Mx{\Omega}^{2} = \begin{bmatrix} \Mx{\Omega}_{1}^{d} \\ \Mx{\Omega}_{2}^{d} \end{bmatrix} \kr \cdots \kr \Mx{\Omega}^{2}$, where $\Mx{\Omega}_{1}^{d}$ corresponds to the first $n_{d}$ rows of $\Mx{\Omega}^{d}$ and $\Mx{\Omega}_{2}^{d}$ to its last $\hat{n}_{d}$ rows. Notice that our sketching matrix is composed of two blocks of KRP sketching matrices, $\Mx{ \hat{\Omega} }^{2} = \begin{bmatrix} \Mx{ \hat{\Omega} }^{2}_{1} \\ \Mx{ \hat{\Omega} }^{2}_{2} \end{bmatrix} = \begin{bmatrix} \Mx{\Omega}_{1}^{d} \kr \cdots \kr \Mx{\Omega}^{2} \\  \Mx{\Omega}_{2}^{d} \kr \cdots \kr \Mx{\Omega}^{2} \end{bmatrix}$. Instead of sketching $\Mx{C}_{1}$ directly, we sketch both of its blocks independently and just sum them up, $\Mx{S}_{1} = \Mx{C}_{1} \Mx{ \hat{\Omega} }^{2} = \v{\T{X}_{1}}\h{\T{X}_{2:d}} \Mx{ \hat{\Omega} }^{2}_{1} +  \T{Y}_{(1:1)}\Mx{ \hat{\Omega} }^{2}_{2} $. We have an efficient way of computing these sketches, with \Cref{alg:krp_partial_contractions_rl} we get $\Mx{M}_{2} = \h{\T{X}_{2:d}} \Mx{ \hat{\Omega} }^{2}_{1}$ and with \Cref{alg:krp_partial_contractions_full_tensor} $\Mx{N}_{2} = \T{Y}_{(1:1)}\Mx{ \hat{\Omega} }^{2}_{2}$. After sketching from the right we compute the tall and skinny QR factorization with the desired ranks to get $\Mx{Q}_{1} \in \R^{n_{1} \times s_{1}}$. Such orthogonal matrix is our new core, $\T{Z}_{1} = \Mx{Q}_{1}$. We now compute the coordinates of $\T{X}$ and $\T{Y}$ using this basis, $\h{\T{X}_{2}} \leftarrow \Mx{Q}_{1}^{T} \v{\T{X}_{1}} \h{\T{X}_{2}}$ and $\T{Y} = \T{Y} \times_{1} \Mx{Q}_{1}^{T}$. 

\begin{figure}[pos=!htbp]
    \centering
    \includegraphics[width=0.95\linewidth]{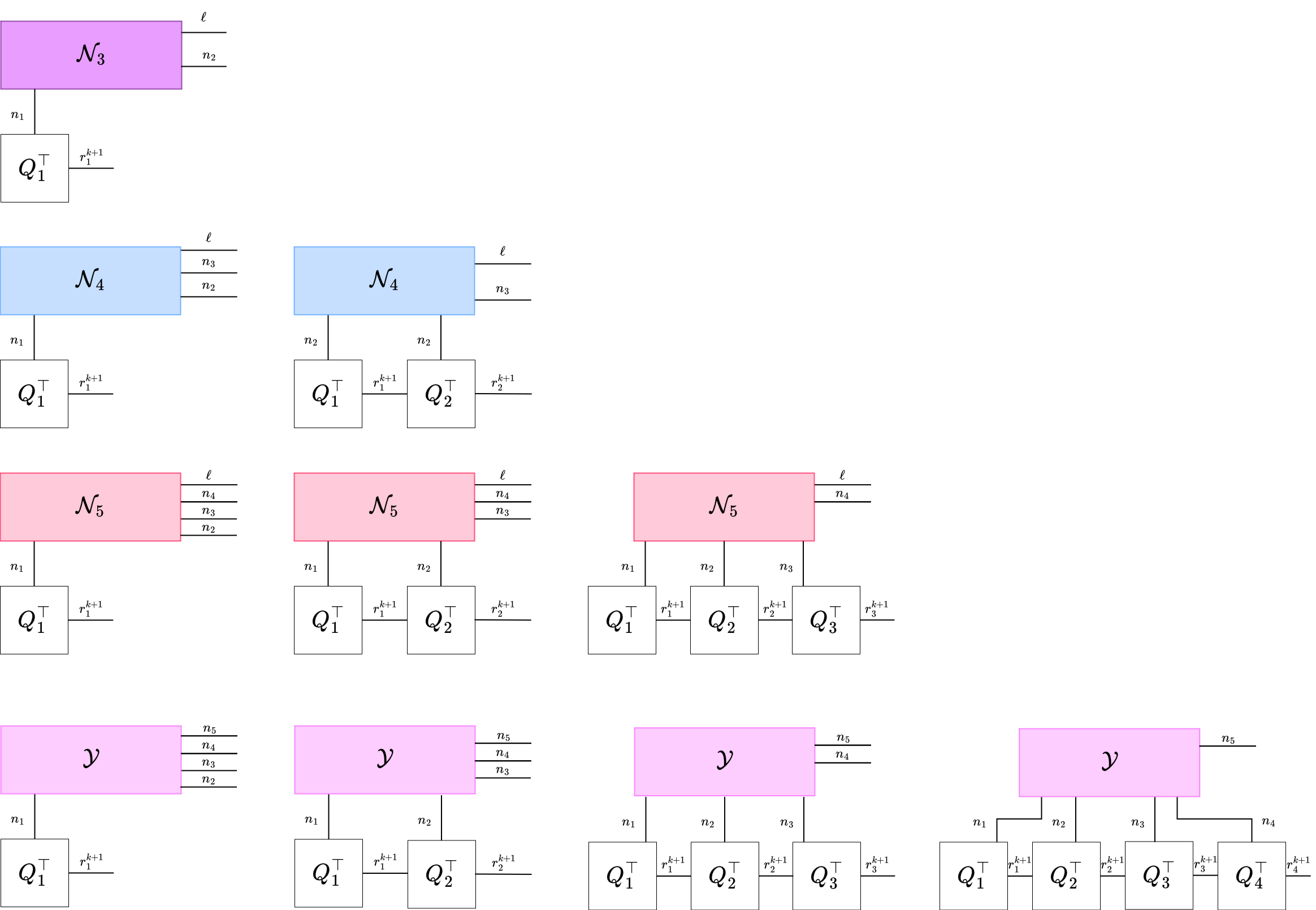}
    \caption{Example of the update sequence needed for $\T{N}_{j}$ with $d = 5$. Each column represents a step after computing the new basis $\Mx{Q}_{k} = \v{\T{Z}_{k}}$. We only need to update the tensor sketches used in the subsequent iterations. $\T{Y}$ also needs to be updated. }
    \label{fig:update_tensor_sketches}
\end{figure}

The matrices $\Mx{M}_{k}$ sketch $\h{\T{X}_{k:d}} \in \R^{r_{k-1} \times n_{k} \cdots n_{d}}$ but the sketching tensors $\T{N}_{k}$ sketch unfoldings of $\T{Y}$. After computing $\T{Z}_{1}$ we need to update the tensor sketches $\T{N}_{k}$ for $k \geq 3$ by doing a mode-$1$ contraction along all the sketches with $\Mx{Q}_{1}^{T}$. This results in sketches of the different unfoldings of $\T{Y} \times_{1} \Mx{Q}_{1}^{T}$. In general, after computing each new orthogonal basis, $\Mx{Q}_{k} = \v{\T{Z}_{k}}$ we need to update the tensor sketches $\T{N}_{j}$ for $j \geq k + 1$. The algorithm for doing so is \Cref{alg:update_tensor_sketches}. Notice that we also need to apply the new basis to $\T{Y}$. A visualization of such updates is shown in \cref{fig:update_tensor_sketches}. When the order of the tensors $d$ or the size of the cores is too large, then this algorithm can be implemented in parallel, since those for different $\T{N}_{j}$ are independent of each other.

\begin{algorithm}[!ht]
  \caption{Update Tensor Sketches}
  \label{alg:update_tensor_sketches}
  \renewcommand{\algname}{algUpdateSketches}
\begin{algorithmic}[1]
    \Require Sketching tensors $\{\T{N}_{j} \}_{j = 2}^{d} \in \R^{s_{k-1} \times n_{k} \times n_{k+1} \times \cdots \times n_{j-1} \times \ell}$ and $\T{Y} \in \R^{s_{k-1} \times n_{k} \times \cdots \times \hat{n}_{d} }$ updated to iteration $k-1$, and $\Mx{Q}_{k} \in \R^{s_{k-1} n_{k} \times s_{k}}$ orthogonal
    \Ensure Sketching tensors are updated with the new projection
    \Function{[$\{\T{N}_{j} \}_{j = 2}^{d}, \T{Y}$]=Update-Tensor-Sketches }{$\{\T{N}_{j} \}_{j = 2}^{d}, \Mx{Q}_{k}, k$} \alglabel{1}
    \For{j = (k+1):d} \alglabel{2}
        \State $\Mx{W} = \Mx{Q}_{k}^{T} \reshape{\T{N}_{j}}{ s_{k-1}n_{k} \times n_{k+1} \cdots n_{j-1} \ell }$ \Comment{Update the $\T{N}_{j}$ sketching tensor} \alglabel{3}
        \State $\T{N}_{j} = \reshape{\Mx{W}}{ s_{k} \times n_{k+1} \times \cdots \times n_{j-1} \times \ell }$ \alglabel{4}
    \EndFor \alglabel{5}
    \State $ \Mx{W} = \Mx{Q}_{k}^{T} \; \reshape{ \T{Y} }{ s_{k-1} n_{k} \times n_{k+1} \cdots \hat{n}_{d} } $ \alglabel{6}
    \State $ \T{Y} = \reshape{ \Mx{W} }{ s_{k} \times n_{k+1} \times \cdots \times \hat{n}_{d} } $ \Comment{Update $\T{Y}$, no sketching} \alglabel{7}
    \EndFunction
\end{algorithmic}
\end{algorithm}

\paragraph{Computational cost} We let $n_{k} = n, s_{k} = s, r_{k} = r$. In \cref{alg:update_tensor_sketches}, \ref{algUpdateSketches:3} at step $j$ is a matrix matrix multiplication with computational cost $2s^{2}n^{j-k}\ell$, adding up the $d-k$ steps yields in a cost smaller than $2s^{2} \ell \frac{n^{d-k+1}}{n-1}$.  Another matrix matrix multiplication is in \ref{algUpdateSketches:6} with computational cost $2s^{2}n^{d-k+1}$. The total computational cost of \cref{alg:update_tensor_sketches} is $C_{Update} = 2s^{2}n^{d-k}\left( \frac{\ell n}{n-1} + n \right)$.

The Randomized TT Incremental Decomposition, \cref{alg:randomized_tt_incremental_decomposition_fixed_ranks}, proceeds sequentially using this strategy: computing the sketch of the concatenated matrix via the two partial contractions algorithms, calculating the new basis, updating the TT cores of $\T{X}$, and updating the tensor sketches $\T{N}_{k}$. The last step of the iteration involves just concatenating the updated TT core $\T{X}_{d} \in \R^{s_{d-1} \times n_{d}}$ with the final updated $\T{Y} \in \R^{s_{d-1} \times \hat{n}_{d}}$.

\begin{algorithm}[!ht]
  \caption{Randomized TT Incremental Decomposition - fixed-ranks}
  \label{alg:randomized_tt_incremental_decomposition_fixed_ranks}
  \renewcommand{\algname}{algTTInc}
\begin{algorithmic}[1]
    \Require TT-tensor $\T{X} = [\T{X}_{1}, \ldots, \T{X}_{d}]$  with TT-ranks $\{r_{k}\}_{k=1}^{d-1}$ and modes $\{n_{k}\}_{k=1}^{d}$, new incoming tensor $\T{Y} \in \R^{n_{1} \times \cdots \times \hat{n}_{d}}$, desired TT ranks $\{s_{k}\}_{k=1}^{d-1}$, sketching dimension $\ell$.
    \Ensure Accumulation TT-tensor $\T{Z} = [\T{Z}_{1}, \ldots, \T{Z}_{d}]$, left orthogonal  with desired TT-ranks $\{s_{k}\}_{k=0}^{d-1}$ with $s_{0} = 1$
    \Function{[\{$\T{Z}_{k}$\}]=TT-Increment-Rand}{$\T{X}$, $\T{Y}$, $\{s_{k}\}, \ell$} \alglabel{1}
    \State Generate Gaussian matrices $\Mx{\Omega}^{j} \in \R^{n_{j} \times \ell}$, $\Mx{\Omega}^{d}_{1} \in \R^{n_{d} \times \ell}$, and $\Mx{\Omega}^{d}_{2} \in \R^{\hat{n}_{d} \times \ell}$ \alglabel{2}
    \State $\{ \T{N}_{j} \}_{j = 2}^{d} = \textproc{Partial-Contractions-Full-KRP}(\T{Y}, \Mx{\Omega}_{2}^{d}, \Mx{\Omega}^{j})$ \alglabel{3}
    \State $\{ \Mx{M}_{j} \}_{j = 2}^{d} = \textproc{Partial-Contractions-KRP}(\T{X}_{j}, \Mx{\Omega}_{1}^{d}, \Mx{\Omega}^{j})$ \alglabel{4}
    \For{k = 1:(d-1)} \alglabel{5}
        \State $ \Mx{S}_{k} = \v{ \T{X}_{k} } \Mx{M}_{k+1} + \reshape{\T{N}_{k+1}}{ s_{k-1}n_{k} \times \ell } $ \alglabel{6}
        \State $ [ \Mx{Q}_{k}, \sim ] = \qr{ \Mx{S}_{k}[:, 1:s_{k}] }$ \Comment{Tall skinny QR} \alglabel{7}
        \State $ \T{Z}_{k} = \reshape{\Mx{Q}_{k}}{ s_{k-1} \times n_{k} \times s_{k} } $ \alglabel{8}
        \State $ [\{\T{N}_{j} \}_{j = 2}^{d}, \T{Y}] = \textproc{Update-Tensor-Sketches}(\{\T{N}_{j} \}_{j = 2}^{d}, \Mx{Q}_{k}, k)$ \alglabel{9}
        \State $ \T{X}_{k+1} \leftarrow \reshape{ \Mx{Q}_{k}^{T}\v{\T{X}_{k}}\h{\T{X}_{k+1}} }{ s_{k} \times n_{k+1} \times r_{k+1} }$ \alglabel{10}
    \EndFor \alglabel{11}
    \State $\h{\T{Z}_{d}} = \begin{bmatrix} \h{\T{X}_{d}} & \reshape{\T{Y}}{s_{d-1} \times \hat{n}_{d}} \end{bmatrix}$ \Comment{Append to last core} \alglabel{12}
    \EndFunction
\end{algorithmic}
\end{algorithm}

\paragraph{Computational cost} 
The computational cost of \cref{alg:randomized_tt_incremental_decomposition_fixed_ranks} depends on the computational cost of \cref{alg:krp_partial_contractions_full_tensor}, $C_{PartContFull}$, \cref{alg:krp_partial_contractions_rl}, $C_{PartCont}$, \cref{alg:update_tensor_sketches}, $C_{Update}$, a QR decomposition and matrix matrix multiplication. Thus the total computational cost assuming $n_{k} = n, s_{k} = s$, and $r_{k} = r$ is $C_{RandInc} = 2\ell n^{d-1}\left( n + \frac{n}{n-1} \right) + 2 s n^{d-1}\left( \ell \frac{n}{n-1} + n \right)\left( 1 + \frac{s}{n - 1} \right) + \bigO{ dn( r^{2}\ell + sr\ell + s^{3} + s^{2}r ) }$.

\subsection{Adaptive Algorithm}
\label{ssec:adaptive_algorithm}

We now tackle the problem of finding an approximation $\T{Z}$ to the true accumulation tensor $\T{Z}^{\text{true}}$ up to some prescribed relative error $\varepsilon$, i.e. $\| \T{Z}^{\text{true}} - \T{Z} \|_{F} \leq \varepsilon \| \T{Z}^{\text{true}} \|_{F}$. Our adaptive randomized TT Incremental Decomposition is motivated by our fixed-rank algorithm, \Cref{alg:randomized_tt_incremental_decomposition_fixed_ranks}, and the adaptive randomized range finder algorithm, \Cref{alg:adap_rand_range_finder}. Similar to the fixed-rank version, it incrementally builds the TT cores $\T{Z}_{k}$ one at a time by using an adaptive range finder strategy and block orthogonalization. We use an estimate of the norm of the residual as stopping criterion for the basis expansion. 

The algorithm requires three positive user defined parameters: $\rho_{1} > 0$ is the ratio for the initial sketching dimension defined as $\ell = \lceil \rho_{1} \max_{k} \{ r_{k} \} \rceil$; $\rho_{2}$ is the ratio for the initial output TT ranks to consider, $s_{k} = \lceil \rho_{2} r_{k} \rceil$; $\rho_{3}$ is the ratio for the block increase size for the basis expansion defined as $b_{k} = \lceil \rho_{3} r_{k} \rceil$. Notice that if $\rho_{2} < 1$ then our algorithm initially considers smaller ranks than the ones of the original TT tensor $\T{X}$, in comparison to TT-ICE our method can decrease ranks if better bases are found. 

After computing the initial sketching dimension $\ell$, output TT ranks $\{s_{k}\}$, and increment block sizes $\{b_{k}\}$, the main structure is similar to our fixed-rank approach: compute the sketch of the concatenated matrix via the two partial contraction algorithms, and compute the new orthogonal basis. We then compute the residual matrix using \Cref{alg:generate_residual_sketches} to determine if the desired accuracy has been reached or the basis needs to be further expanded by adding more columns to $\Mx{Q}_{k}$. 

For an iteration step $k$, after computing a new orthogonal basis $\Mx{Q}_{k}$, given the updated $\T{Y}$, the sketching matrices $\{ \Mx{M}_{j} \}_{j = k}^{d}$ and the sketching tensor $\{ \T{N}_{j}\}_{j = k}^{d}$, \Cref{alg:generate_residual_sketches} first assesses whether or not the sketching dimension needs to be increased. If the current sketching dimension is smaller than the columns in $\Mx{Q}_{k}$ plus the size of the block increase, then we need to re-sketch via \cref{alg:krp_partial_contractions_rl} and \cref{alg:krp_partial_contractions_full_tensor} to then append the new sketches to the old ones. In our setting, we double the sketching dimension each time, but any increment works. Verifying that $\Mx{Q}_{k}$ is a good basis for the column space of $\Mx{C}_{k} = \begin{bmatrix} \v{\T{X}_{k}}\h{\T{X}_{(k+1):d}} & \reshape{\T{Y}}{s_{k-1} n_{k} \times n_{k+1}\cdots n_{d-1}\hat{n}_{d} } \end{bmatrix}$ is expensive but is avoidable by re-sketching $\Mx{C}_{k}$ from the right to get $\Mx{S}_{k}$ and setting the residual sketch as the component of $\Mx{S}_{k}$ that is orthogonal to the column space of $\Mx{Q}_{k}$. 

\begin{algorithm}[!ht]
  \caption{Generate Residual Sketches}
  \label{alg:generate_residual_sketches}
  \renewcommand{\algname}{algResSketches}
\begin{algorithmic}[1]
    \Require $\{ \Mx{M}_{j} \}_{j = k}^{d}$, $\{ \T{N}_{j} \}_{j = k}^{d}$, $\T{Y}$, TT cores $\{ \T{X}_{j} \}_{j = k}^{d}$, $\Mx{Q}_{k}$ orthogonal factor of the previously computed sketch, $\ell$ sketching dimension, $b_{k}$ new columns to append to $\Mx{Q}_{k}$
    \Ensure If necessary the sketches $\{ \Mx{M}_{j} \}_{j = k}^{d}$ and $\{ \T{N}_{j} \}_{j = k}^{d}$ are updated to have a bigger and updated sketching dimension $\ell$, the residual $\Mx{S}_{k}$ is updated.
    \Function{[ $\Mx{S}_{k}, \{ \Mx{M}_{j} \}_{j = k}^{d}, \{ \T{N}_{j} \}_{j = k}^{d}$, $\ell$ ]=GRS}{$ \T{Y}, \{ \Mx{M}_{j} \}_{j = k}^{d}, \{ \T{N}_{j} \}_{j = k}^{d},\{ \T{X}_{j} \}_{j = k}^{d}, \Mx{Q}_{k}, \ell, b_{k}  $} \alglabel{1}
    \If{ $\col{ \Mx{ M }_{k+1} } < \col{ \Mx{Q}_{k} } + b_{k}$ } \Comment{Bigger sketching dimension needed} \alglabel{2}
        \State Generate new Gaussians $\Mx{\Omega}^{d}_{1} \in \R^{n_{d} \times \ell}$, $\Mx{\Omega}^{d}_{2} \in \R^{\hat{n}_{d} \times \ell}$, $\{ \Mx{\Omega}^{j} \}_{j = k}^{d} \in \R^{n_{j} \times \ell}$ \alglabel{3}
        \State $\{ \T{N}_{j}^{\text{new}} \}_{j = 2}^{d} = \textproc{Partial-Contractions-Full-KRP}(\T{Y}, \Mx{\Omega}_{2}^{d}, \{\Mx{\Omega}^{j} \}_{j = k}^{d})$ \alglabel{4}
        \State $\{ \Mx{M}_{j}^{\text{new}} \}_{j = 2}^{d} = \textproc{Partial-Contractions-KRP}( \{ \T{X}_{j} \}_{j = k}^{d}, \Mx{\Omega}_{1}^{d}, \{\Mx{\Omega}^{j} \}_{j = k}^{d})$ \alglabel{5}
        \For{ $j = k+1:d$ } \alglabel{6}
            \State $\Mx{M}_{j} \leftarrow \begin{bmatrix} \Mx{M}_{j} & \Mx{M}_{j}^{\text{new}} \end{bmatrix}$ \Comment{ Bigger sketching dimension, $r_{j-1} \times 2\ell$ } \alglabel{7}
            \State $\Mx{N}_{j} \leftarrow \begin{bmatrix} \Mx{N}_{j} & \Mx{N}_{j}^{\text{new}} \end{bmatrix}$ \Comment{Bigger sketching dimension, $s_{k-1} n_{k} \cdots n_{j-1} \times 2\ell$ } \alglabel{8}
        \EndFor \alglabel{9}
        \State $\ell \leftarrow 2\ell$ \alglabel{10}
    \EndIf \alglabel{11}
    \State $\Mx{S}_{k} = \v{ \T{X}_{k} } \Mx{M}_{k+1}[:, \col{\Mx{Q}_{k}} + 1 : \col{\Mx{Q}_{k}} + b_{k} ] + \reshape{\T{N}_{k+1}}{s_{k-1}n_{k} \times \ell } [:, \col{\Mx{Q}_{k}} + 1 : \col{\Mx{Q}_{k}} + b_{k} ]$ \alglabel{12}
    \State $\Mx{S}_{k} \leftarrow \Mx{S}_{k} - \Mx{Q}_{k} \left( \Mx{Q}_{k}^{T} \Mx{S}_{k} \right)$ \Comment{Updated residual} \alglabel{13}
    \EndFunction
\end{algorithmic}
\end{algorithm}

After computing the residual sketch $\Mx{S}_{k}$ via \Cref{alg:generate_residual_sketches}, the local error can be approximated as discussed in \cite{daas_adaptive_2025} with $\| \Mx{S}_{k} \|_{F}/ \sqrt{\col{\Mx{S}_{k}}}$. The residual sketch uses fresh columns, which makes the estimator unbiased. We keep expanding the basis while the estimated error exceeds $\tau$ and the rank is below its maximum, as seen in \ref{algTTIncAdapt:15}-\ref{algTTIncAdapt:19} in \Cref{alg:randomized_tt_incremental_decomposition_adaptive}. To do so we first compute, in \ref{algTTIncAdapt:15}, the QR factorization of the residual sketch to get the orthonormal directions not captured by the current basis $\Mx{Q}_{k}$. To prevent a loss in orthogonality we reorthogonalize the new directions with respect to the current basis as in \ref{algTTIncAdapt:16}. Then we expand the basis and generate the new residual sketch, \ref{algTTIncAdapt:17} and \ref{algTTIncAdapt:18}.

After obtaining the required orthogonal basis $\Mx{Q}_{k}$ we have computed the new TT rank $s_{k}$ and the new TT core $\v{ \T{Z}_{k} } = \Mx{Q}_{k}$. As in the fixed-rank case, we update the TT cores of $\T{X}$, the tensor sketches $\T{N}_{k}$, and $\T{Y}$. To compute the last TT core of $\T{Z}$ we concatenate the updated TT core $\T{X}_{d} \in \R^{s_{d-1} \times n_{d}}$ with the final updated part of $\T{Y} \in \R^{s_{d-1} \times \hat{n}_{d}}$.

\begin{algorithm}[!ht]
  \caption{Randomized TT Incremental Decomposition, Adaptive}
  \label{alg:randomized_tt_incremental_decomposition_adaptive}
  \renewcommand{\algname}{algTTIncAdapt}
\begin{algorithmic}[1]
    \Require TT tensor $\T{X} \in \R^{n_{1} \times \cdots \times n_{d}}$ with TT ranks $\{ r_{k}\}_{k = 1}^{d-1}$, incoming tensor \textbf{not} in TT format $\T{Y} \in \R^{n_{1} \times \cdots \times \hat{n}_{d}}$, desired accuracy $\varepsilon$, $\rho_{1} > 0$ ratio for initial sketching dimension, $\rho_{2} > 0$ ratio for initial output TT ranks, $\rho_{3} > 0$ ratio for block increase
    \Ensure Accumulation TT-tensor $\T{Z} = [ \T{Z}_{1}, ..., \T{Z}_{d} ]$ left orthogonal with TT-ranks $\{ s_{k} \}_{k = 1}^{d-1}$ and $\| \T{Z} - \T{Z}^{\text{true}} \|_{F} / \| \T{Z}^{\text{true}} \|_{F} \leq \varepsilon/\sqrt{1 - \eta}$ with probability greater or equal to $1 - \delta$ as explained in \cref{ssec:error_analysis}.
    \Function{[ $\{ \T{Z}_{k} \}$ ]=TT-Increment-Rand-Adaptive}{$ \T{X}, \T{Y}, \varepsilon, \rho_{1}, \rho_{2}, \rho_{3} $} \alglabel{1}
    \State $\ell = \lceil {\rho_{1}\max_{k}\{r_{k}\}} \rceil$ \Comment{Initial sketching dimension} \alglabel{2}
    \State $\{ s_{k} \}_{k = 1}^{d-1} = \{ \lceil \rho_{2} r_{k} \rceil \}_{k = 1}^{d-1}$ \Comment{Initial TT ranks for $\T{Z}$} \alglabel{3}
    \State $\{ b_{k} \}_{k = 1}^{d-1} = \{ \lceil \rho_{3} r_{k} \rceil \}_{k = 1}^{d-1}$ \Comment{Initial increment block sizes} \alglabel{4}
    \State $ \| \T{Z}^{\text{true}} \|_{F}^{2} = \| \T{X} \|_{F}^{2} + \| \T{Y}\|_{F}^{2}$ \alglabel{5}
    \State $\tau = \varepsilon \| \T{Z}^{\text{true}} \|_{F} / \sqrt{d-1}$ \Comment{Local error tolerance at each core} \alglabel{6}
    \State Generate Gaussian matrices $\Mx{\Omega}^{d}_{1} \in \R^{n_{d} \times \ell}$, $\Mx{\Omega}^{d}_{2} \in \R^{\hat{n}_{d} \times \ell}$, $\{ \Mx{\Omega}^{k} \}_{k = 1}^{d} \in \R^{n_{k} \times \ell}$ \alglabel{7}
    \State $\{ \T{N}_{k} \}_{k = 1}^{d} = \textproc{Partial-Contractions-Full-KRP}(\T{Y}, \Mx{\Omega}_{2}^{d}, \{\Mx{\Omega}^{k} \}_{k = 1}^{d})$ \alglabel{8}
    \State $\{ \Mx{M}_{k} \}_{k = 1}^{d} = \textproc{Partial-Contractions-KRP}( \{ \T{X}_{k} \}_{k = 1}^{d}, \Mx{\Omega}_{1}^{d}, \{\Mx{\Omega}^{k} \}_{k = 1}^{d})$ \alglabel{9}
    \For{ $k = 1:(d-1)$ } \alglabel{10}
        \State $\Mx{N}_{k+1} = \reshape{\T{N}_{k+1}}{s_{k-1}n_{k} \times \ell}$ \alglabel{11}
        \State $\Mx{S}_{k} = \v{ \T{X}_{k} } \Mx{M}_{k + 1}[:, 1:s_{k}] + \Mx{N}_{k+1}[:, 1:s_{k}]$ \alglabel{12}
        \State $[\Mx{Q}_{k}, \sim] = \qr{\Mx{S}_{k}}$ \Comment{Tall and skinny QR} \alglabel{13}
        \State $[ \Mx{S}_{k}, \{ \Mx{M}_{j} \}_{j = k}^{d}, \{ \T{N}_{j} \}_{j = k}^{d}, \ell] = \textproc{GRS}(\T{Y}, \{ \Mx{M}_{j} \}_{j = k}^{d}, \{ \T{N}_{j} \}_{j = k}^{d},\{ \T{X}_{j} \}_{j = k}^{d}, \Mx{Q}_{k}, \ell, b_{k})$ \alglabel{14}
        \While{$\| \Mx{S}_{k} \|_{F}/\sqrt{\col{\Mx{S}_{k}}} > \tau \textproc{ and } \row{\Mx{Q}_{k}} > \col{\Mx{Q}_{k}}$} \alglabel{15}
            \State $[\Mx{Q}_{k}^{\text{new}}, \sim] = \qr{ \Mx{S}_{k}[:, 1:b_{k}] }$ \Comment{New set of columns} \alglabel{16}
            \State $[\Mx{Q}_{k}^{\text{new}}, \sim] \leftarrow \qr{ \Mx{Q}_{k}^{\text{new}} - \Mx{Q}_{k} \left( \Mx{Q}_{k}^{T} \Mx{Q}_{k}^{\text{new}} \right) }$ \Comment{Reorthogonalization} \alglabel{17}
            \State $\Mx{Q}_{k} \leftarrow \begin{bmatrix}\Mx{Q}_{k} & \Mx{Q}_{k}^{\text{new}} \end{bmatrix} $ \Comment{Expand basis} \alglabel{18}
            \State $[ \Mx{S}_{k}, \{ \Mx{M}_{j} \}_{j = k}^{d}, \{ \T{N}_{j} \}_{j = k}^{d}, \ell] = \textproc{GRS}(\T{Y}, \{ \Mx{M}_{j} \}_{j = k}^{d}, \{ \T{N}_{j} \}_{j = k}^{d},\{ \T{X}_{j} \}_{j = k}^{d}, \Mx{Q}_{k}, \ell, b_{k})$ \alglabel{19}
        \EndWhile \alglabel{20}
        \State $s_{k} = \col{\Mx{Q}_{k}}$ \Comment{New updated TT rank} \alglabel{21}
        \State $\T{Z}_{k} = \reshape{\Mx{Q}_{k}}{s_{k-1} \times n_{k} \times s_{k}}$ \Comment{Save left orthogonal core} \alglabel{22}
        \State $[ \{\T{N}_{j}\}_{j = k}^{d}, \T{Y} ] = \textproc{Update-Tensor-Sketches}(  \{\T{N}_{j}\}_{j = k}^{d}, \Mx{Q}_{k}, k ) $  \alglabel{23}
        \State $\h{\T{X}_{k+1}} \leftarrow \Mx{Q}_{k}^{T} \v{\T{X}_{k}} \h{\T{X}_{k+1}}$ \alglabel{24}
    \EndFor \alglabel{25}
    \State $\T{Z}_{d} = \begin{bmatrix} \T{X}_{d} & \T{Y} \end{bmatrix}$ \Comment{Set last core} \alglabel{26}
    \EndFunction
\end{algorithmic}
\end{algorithm}

\subsection{Error Analysis}
\label{ssec:error_analysis}

Showing that \cref{alg:randomized_tt_incremental_decomposition_adaptive} achieves the desired level of accuracy is a two step process: we first show that if $\hat{e}_{k} = \| \Mx{S}_{k} \|_{F}/\sqrt{b_{k}}$ computes the exact error $e_{k}$ at each step $k$, then the total squared error is additive with respect to the square of these local errors; then we show that the exact error $e_{k}$ is close to the approximated one $\hat{e}$ with high probability. Throughout this analysis we assume that all the random sketching matrices are independent and that $b_{k} = b$ for all $k$.

Let $\Mx{A}_{k} = \T{Z}^{\text{true}}_{(1:k)} = \begin{bmatrix} \T{X}_{(1:k)} & \T{Y}_{(1:k)} \end{bmatrix} \in \R^{n_{1} \cdots n_{k} \times n_{k+1}\cdots n_{d-1} (n_{d} + \hat{n}_{d})}$. Notice that \cref{alg:randomized_tt_incremental_decomposition_adaptive} returns a left-orthogonal tensor, hence $\Mx{\Phi}_{k-1} = \Mx{I}_{n_{k}} \kron \v{\T{Z}_{1:k-1}}$ are matrices with orthonormal columns and $\v{\T{Z}_{1:k}} = \Mx{\Phi}_{k-1} \v{\T{Z}_{k}}$, where $\v{\T{Z}_{1:k}} \in \R^{n_{1} \cdots n_{k} \times s_{k}}$ denotes the mode-$k$ unfolding of the products of the left $k$ cores. At the beginning of iteration $k$, we set
\[ \Mx{C}_{k} = \begin{bmatrix} \v{\T{X}_{k}} \h{\T{X}_{k+1:d}} & \reshape{\T{Y}}{s_{k-1} n_{k} \times n_{k+1}\cdots n_{d-1}\hat{n}_{d} } \end{bmatrix} = \Mx{\Phi}_{k-1}^{T} \Mx{A}_{k}. \]

As previously explained, for computing the range and approximate the error, we use the sketched matrix $\Mx{S}_{k} = \Mx{C}_{k} \Mx{\hat{\Omega}}^{k+1}[:, \mathcal{J}]$ for some index set $\mathcal{J}$ of size $b$. For the last iteration, both \cref{alg:randomized_tt_incremental_decomposition_fixed_ranks} and \cref{alg:randomized_tt_incremental_decomposition_adaptive} compute 
\begin{align}
    \label{eq:Zd-1}
    \T{Z}_{(1:d-1)} &= \v{\T{Z}_{1:d-1}} \v{\T{Z}_{1:d-1}}^{T} \Mx{A}_{d-1} = \v{\T{Z}_{1:d-1}} \v{\T{Z}_{1:d-1}}^{T} \T{Z}^{\text{true}}_{(1:d-1)}.
\end{align} 

\begin{lemma}
\label{lemma:1}
    Let $\Mx{R}_{k} = ( \Mx{I} - \v{\T{Z}_{k}} \v{\T{Z}_{k}}^{T} ) \Mx{C}_{k}$ and $e_{k} = \| \Mx{R}_{k} \|_{F}$. Then
    \[ \| \T{Z}^{\text{true}} - \T{Z} \|_{F}^{2} = \sum_{k = 1}^{d-1} e_{k}^{2}. \]
    In particular, if $e_{k} \leq \tau$ for all $k$ then $\| \T{Z}^{\text{true}} - \T{Z} \|_{F} \leq \varepsilon \|\T{Z}^{\text{true}}\|_{F} $.
\end{lemma}

\begin{proof}
    The following calculations are similar to the telescoping argument in the error for the TT-SVD algorithm. Let $\Mx{\Pi}_{k}$ be the linear operator acting on tensors $\T{W}$ such that $( \Mx{\Pi}_{k} \T{W} )_{(1:k)} = \v{\T{Z}_{1:k}} \v{\T{Z}_{1:k}}^{T} \T{W}_{(1:k)}$ and set $\Mx{\Pi}_{0} = \Mx{I}$. Due to the previously discussed properties of $\Mx{\Phi}_{k-1}$, we have that $\Mx{\Pi}_{k-1} = \Mx{\Phi}_{k-1} \Mx{\Phi}_{k-1}^{T}$, and $\Mx{\Pi}_{k} = \Mx{\Phi}_{k-1} \v{\T{Z}_{k}} \v{\T{Z}_{k}}^{T} \Mx{\Phi}_{k-1}^{T}$ the projectors are nested. Furthermore, $\Mx{\Pi}_{k-1} - \Mx{\Pi}_{k}$ are orthogonal projectors with mutually orthogonal ranges. From \cref{eq:Zd-1} we get that $\T{Z} = \Mx{\Pi}_{d-1} \T{Z}^{\text{true}}$. Since $\Mx{I} - \Mx{\Pi}_{d-1} = \sum_{k = 1}^{d-1} (\Mx{\Pi}_{k-1} - \Mx{\Pi}_{k})$ and using their mutual orthogonality, we get that 
    \begin{align*}
        \| \T{Z}^{\text{true}} - \T{Z} \|_{F}^{2} &= \sum_{k = 1}^{d-1} \| \Mx{\Phi}_{k-1}(\Mx{I} - \v{\T{Z}_{k}}\v{\T{Z}_{k}}^{T} )\Mx{\Phi}_{k-1}^{T} \Mx{A}_{k} \|_{F}^{2} \\
        &= \sum_{k = 1}^{d-1} \| (\Mx{I} - \v{\T{Z}_{k}}\v{\T{Z}_{k}}^{T} ) \Mx{C}_{k} \|_{F}^{2} \\
        &= \sum_{k = 1}^{d-1} e_{k}^{2}.
    \end{align*}
\end{proof}

Now we need to show that $e_{k}$ and $\hat{e}_{k}$ are close with high probability. Although the following analysis is for the KRP sketching matrices, it can easily be extended for TTStack \cite{cazeaux_linear-scaling_2026} by changing $3^{d-k}-1$ to $(1 + 2/R)^{d-k - 1}$, where $R$ is a construction parameter in TTStack. The presented bound can also be extended to non-Gaussian factors using  \cite{musco26tight}.

\begin{lemma}
\label{lemma:2}
    Let the sketching blocks be of size at least $b \geq (3^{d-1} - 1)(d-1)/(\eta^{2} \delta)$, when $\hat{e}_{k} \leq \varepsilon \| \T{Z}^{\text{true}} \|_{F}/\sqrt{d-1}$ for all $k$ and $\eta \in (0, 1)$ then for $\delta \in (0, 1)$
    \[ \| \T{Z}^{\text{true}} - \T{Z} \|_{F} \leq \frac{\varepsilon}{\sqrt{(1-\eta)}} \| \T{Z}^{\text{true}} \|_{F} \]
    holds with probability greater or equal to $1-\delta$.
\end{lemma}

\begin{proof}
    Let $\Mx{\hat{\Omega}}^{k+1}(:, \mathcal{J}) = \Mx{\Psi}_{k+1}$ be the columns used with $| \mathcal{J}| = b_{k} = b$, the estimator used to approximate the error at step $k$ has the form
    
    \begin{align*}
        \hat{e}_{k}^{2} &= \frac{\| \Mx{R}_{k} \Mx{\Psi}_{k+1} \|_{F}^{2} }{b} = \frac{1}{b} \sum_{i = 1}^{b} \Mx{Y}_{i} = \frac{1}{b} \sum_{i = 1}^{b} \trace{ \Mx{\Psi}^{i T}_{k+1} \Mx{R}_{k}^{T}\Mx{R}_{k} \Mx{\Psi}^{i}_{k+1} },
    \end{align*}
    where $\Mx{Y}_{i} = \| \Mx{R}_{k} \Mx{\Psi}^{i}_{k+1} \|_{F}^{2}$, and $\Mx{\Psi}^{i}_{k+1}$ is the $i$-th column of $\Mx{\Psi}_{k+1}$. Using Lemma 7.4 in \cite{cazeaux_linear-scaling_2026}, their proof of Lemma 7.10 the isotropy of $\Mx{\Psi}_{k+1}$, and $\ExV{\Mx{Y}_{i}} = \trace{ \Mx{R}_{k}^{T}\Mx{R}_{k} }$ yields
    
    \begin{align*}
        \ExV{\Mx{Y}_{i}^{2}} &= \ExV{ (\trace{ \Mx{\Psi}^{iT}_{k+1} \Mx{R}_{k}^{T}\Mx{R}_{k} \Mx{\Psi}^{i}_{k+1} })^{2} } \leq \sum_{\mathcal{I} \subseteq [d]} \gamma_{\mathcal{I}} \| \tracesub{ \Mx{R}_{k}^{T}\Mx{R}_{k} }{\mathcal{I}} \|_{F}^{2},
    \end{align*}
    
    where $\gamma_{\mathcal{I}} \geq 0$, the sum is taken over all the subsets of the $d-k$ modes ($2^{d-k}$ of such subsets) and $\tracesub{ \Mx{R}_{k}^{T}\Mx{R}_{k} }{\gamma}$ is the partial trace of $\Mx{R}_{k}^{T}\Mx{R}_{k}$ over those modes. Due to Lemma 7.4 in \cite{cazeaux_linear-scaling_2026}, $\sum_{\mathcal{I} \subseteq [d]} \gamma_{\mathcal{I}} = 3^{d-k}$, thus $\ExV{\Mx{Y}_{i}^{2}} \leq 3^{d-k} ( \trace{ \Mx{R}_{k}^{T}\Mx{R}_{k} } )^{2}$.
    The estimator $\hat{e}_{k}^{2}$ is just the mean of $b$ i.i.d. copies of $\Mx{Y}_{i}$. We use Chebyshev's inequality to bound its deviation from its mean using $\var{\hat{e}_{k}^{2}} \leq (3^{d-k} - 1)e_{k}^{4}/b$ to get
    \begin{align*}
        \Prob{ | \hat{e}_{k}^{2} - e_{k}^{2} | > \eta e_{k}^{2} } \leq \frac{3^{d-k} - 1}{b\eta^{2}},
    \end{align*}
    for every $\eta \in (0,1)$ for each mode. Rewriting such result with $b \geq (3^{d-k} - 1)/(\eta^{2}\hat{\delta})$, applying \cref{lemma:1}, and a union bound over the $d-1$ modes with $\hat{\delta}= \delta/(d-1)$ yields the desired result.
\end{proof}

The above error bound is tight as shown in \cite{cazeaux_linear-scaling_2026}, equality is attained for rank-one Kronecker residuals. In other cases such bound is pessimistic, our experiments rely on observed behavior. The guarantee applies to a variant that draws fresh sketches at each step, in practice the estimator is used heuristically. 

\section{Numerical Experiments}
\label{sec:numerical_experiments}

In this section, we compare the performance of Randomized TT Incremental Decomposition in its fixed-rank and adaptive versions with existing approaches such as TT-ICE. In all the experiments, the TT-SVD method, \cref{alg:tt_SVD}, is applied to obtain an initial TT decomposition. The relative error in the following experiments is calculated as $\| \T{Z} - \T{Z}^{\text{true}} \|_{F} / \| \T{Z}^{\text{true}} \|_{F} $. Compression ratio of a TT tensor with ranks $r_{k}$ is defined as $CR = \prod_{i = 1}^{d} n_{i} / \sum_{i = 1}^{d} r_{i-1}n_{i}r_{i}$, higher values mean better compression. Code required to reproduce the following results is available at \href{https://github.com/mtzmarianaa/randTensorStream}{https://github.com/mtzmarianaa/randTensorStream}.

\subsection*{Hardware Description}
\label{ssec:hardware_description}

We perform all the timing experiments using MATLAB version R2025b on a machine with the following configuration: CPU: Apple M2 @ 8x 3.49 GHz, RAM: 16 GB, SWAP: dynamic, OS: macOS Tahoe (Version 26.5.1).

\subsection{Multivariate Functions}
\label{ssec:multivariate_functions}

\paragraph{Problem setup}
In our first set of experiments, the tensor $\T{X}$ is defined entrywise by five-dimensional functions. We report the results using the Genz Corner Peak function, $f$, and the imaginary part of the Helmholtz Green's function in 2D, $\operatorname{Im}(g)$, defined below. All tensors considered in this section are of size $24 \times 24 \times 24 \times 24 \times 512$ defined by evaluating the Corner Peak and Helmholtz functions on a uniform grid. Our methods were also tested on other functions such as the Hilbert, Schaffer, and Ackley functions. Such experiments, available in our code, follow the same trend as the Corner Peak function and Helmholtz Green's function. For the Corner Peak function, $c$ was first set to $[16, 8, 4, 2, 1]$ and then rescaled so that $\| c \|_{1} = 25$.

\begin{align*}
    f(x) &= (1 + c^{T}x)^{-6} & x \in [0, 1]^{5}, \|c\|_{1} = 25 \\
    g(x, y, \kappa) &= \frac{i}{4}H_{0}^{(1)}(\kappa \| x - y\|_{2}) & x \in [0, 1]^{2}, y \in [2, 3] \times [0, 1], \kappa \in [1, 10]
\end{align*}

\begin{figure}[pos=!htbp]
    \centering
    \includegraphics[width=0.95\linewidth]{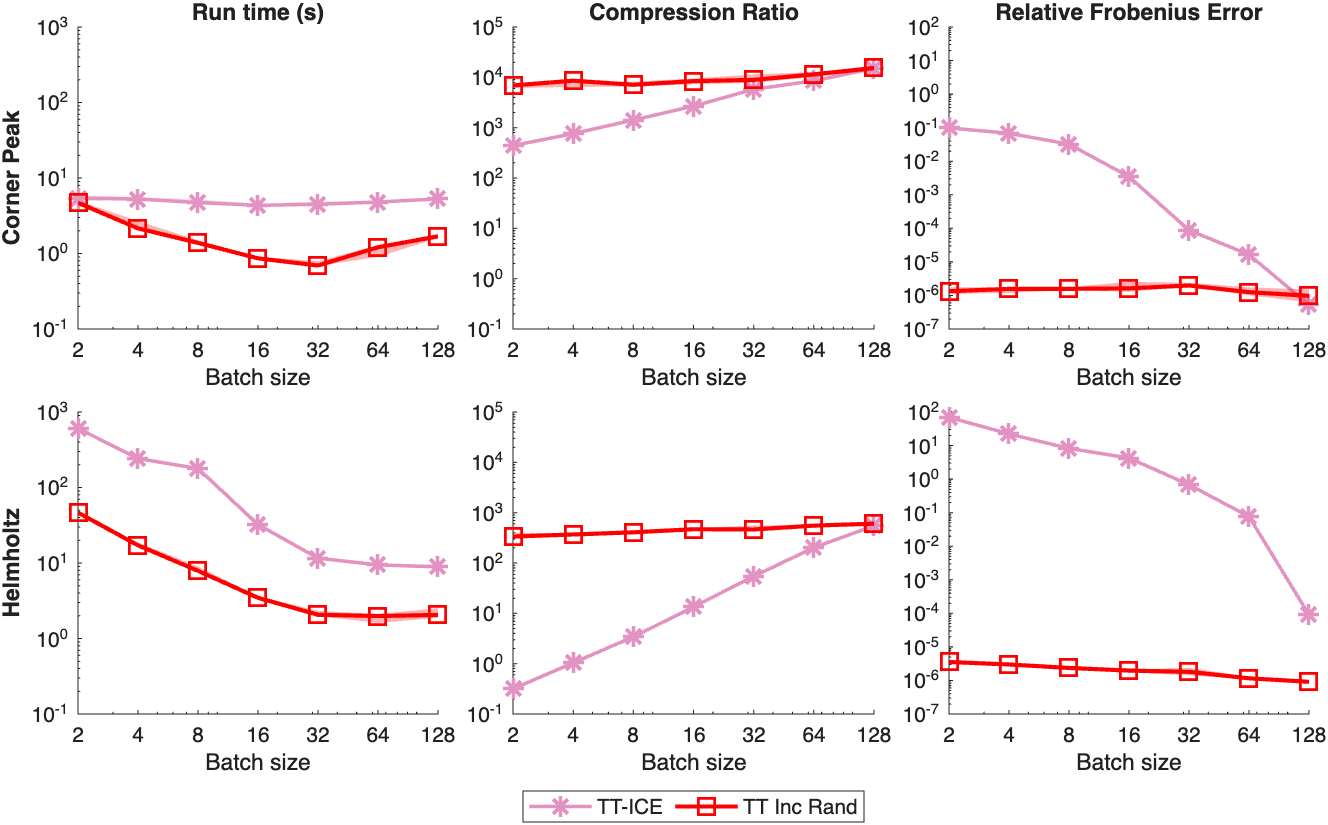}
    \caption{Results of computing the TT factorization with target accuracy $10^{-6}$ of tensors of size $24  \times 24 \times 24 \times 24 \times 512$. We process them in batches of sizes $24  \times 24 \times 24 \times 24 \times b$ and vary $b$. Left column: run time comparison of incremental methods on the Corner Peak (top) and Helmholtz Green's function (bottom) examples. Middle column: Compression ratio. Right column: Relative Frobenius error obtained. The markers show the median over 10 independent trials, shaded regions track
    the 25th and 75th percentiles.}
    \label{fig:times_compRat_errs_batches_paper_log}
\end{figure}

To build TT representations of our evaluated functions, we used one-shot algorithms (TT-SVD and TT-Cross) and incremental ones (TT-ICE, TT-ICE rand, and randomized TT Incremental). We used the \texttt{greedy2\_cross} function from the TT-Toolbox in MATLAB. For the incremental ones, we process $\T{X}$ in smaller tensors of sizes $24 \times 24 \times 24 \times 24 \times 16$, the batch size $16$ was selected based on a trial and error experiment, shown in \cref{fig:times_compRat_errs_batches_paper_log}. The first batch is computed via TT-SVD while the subsequent ones are computed with the incremental TT methods until the final size of $\T{X}$ is reached. The randomized version of TT-ICE, TT-ICE rand, is computed using \cref{alg:tt_ice} but substituting the SVD computation in \ref{algTTICE:6}/\ref{algTTICE:12} with the adaptive randomized range finder described in \cref{alg:adap_rand_range_finder}. For the randomized TT Incremental (TT Inc Rand) algorithm, we set $\rho_{1} = 1.5, \rho_{2} = 1.0, \rho_{3} = 0.3$. 

\begin{figure}[pos=!htbp]
    \centering
    \includegraphics[width=0.95\linewidth]{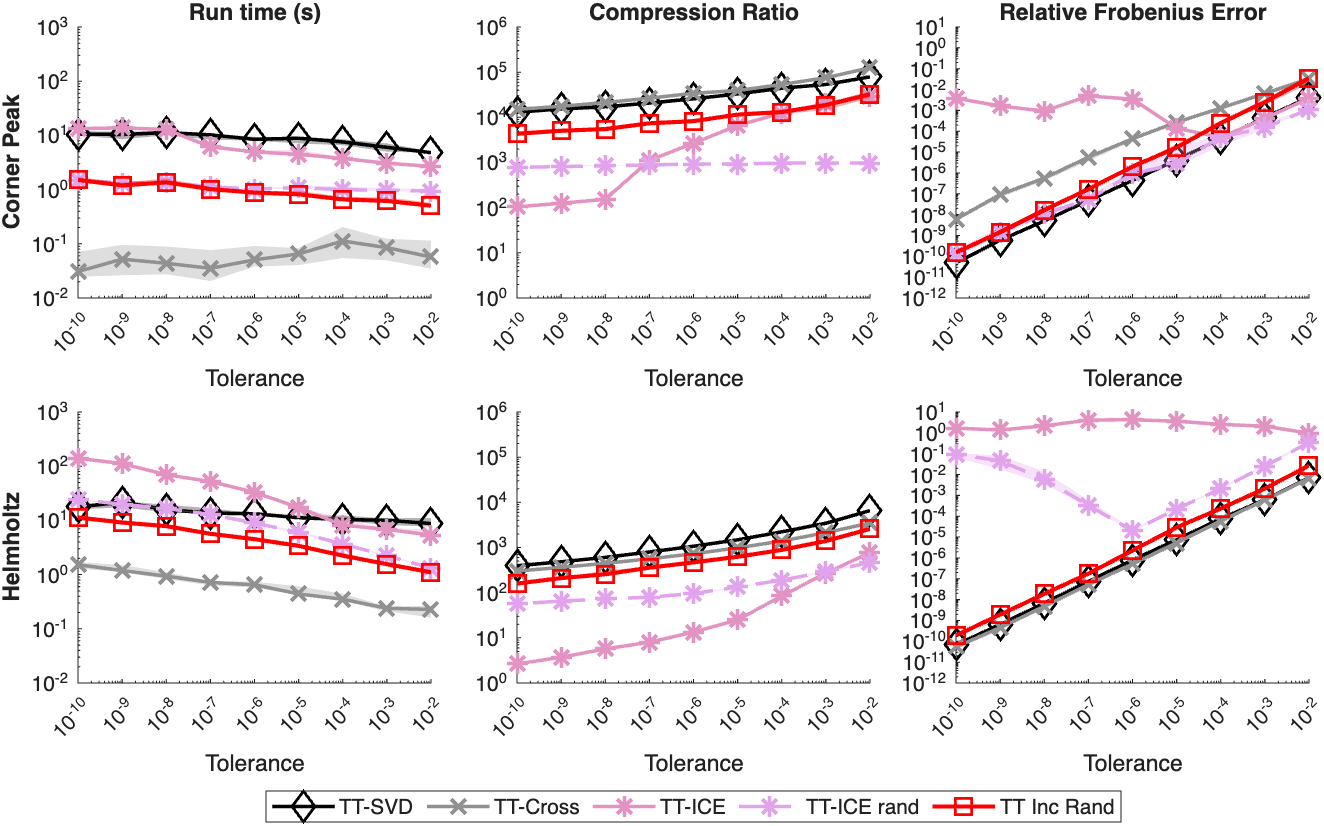}
    \caption{Results of computing the TT factorization with different target accuracies of tensors of size $24  \times 24 \times 24 \times 24 \times 512$ processing them in batches of size $24  \times 24 \times 24 \times 24 \times 16$. Left column: run time comparison of baseline methods on the Corner Peak (top) and Helmholtz Green's function (bottom) examples. Middle column: Compression ratio. Right column: Relative Frobenius error obtained. The markers show the median over 10 independent trials, shaded regions track
    the 25th and 75th percentiles.}
    \label{fig:times_compRat_errs_tols_paper_log}
\end{figure}

\Cref{fig:times_compRat_errs_tols_paper_log} summarizes the experimental results over 10 independent runs. The markers show the median of these runs, the shaded regions present the 25th and 75th percentiles. The plots in the top row show the experiments for $\T{X}$ derived from the Corner Peak function, the bottom ones correspond to the Helmholtz Green's function. The different columns present different quantities measured on the y-axis for different desired tolerances in the adaptive methods on the x-axis. From the incremental methods and for both functions, the run time of randomized TT Incremental is the lowest, compresses the tensor the best and achieves the best accuracy. For low accuracy, $\sim 10^{-2}$, TT-ICE achieves a good compression ratio and is within one order of magnitude from the target accuracy while being more expensive than randomized TT Incremental. In the mid to high accuracy regimes, TT-ICE cannot reach the desired tolerance and fails to compress $\T{X}$. Its randomized variant shows unpredictable behavior not only on these two functions but also in every other function tested. TT-ICE rand can sometimes achieve the desired tolerance but always fails to compress $\T{X}$. Because of this, we omit TT-ICE rand from the subsequent experiments.

The following test explains why the batch size in the previous experiment was set to $16$. For a fixed desired tolerance of $10^{-6}$, we process $\T{X}$ in different batch sizes until $512$ is reached as shown in \cref{fig:times_compRat_errs_batches_paper_log}. Smaller batch sizes require the incremental methods to be used more times to reach the final mode size. Similarly to the last experiment, the markers in such plots show the median in 10 independent experiments, the shaded regions present the 25th and 75th percentiles. We only show the results for the incremental methods: TT-ICE and randomized TT incremental (TT Incremental Rand). For both functions randomized TT incremental shows the lowest run time but for batch sizes that are too small, the run time is comparable to TT-ICE. Selecting a batch size of $16$ results in one of the smallest run times for randomized TT incremental while approximately preserving the desired accuracy and good compression rates. \Cref{fig:times_compRat_errs_batches_paper_log} shows how vulnerable TT-ICE is to the batch size selected: for batches that are too small the final tensor is not compressed and the desired accuracy of $10^{-6}$ is not met. TT-ICE only appends more columns to the basis, the ranks are never reduced and the basis vectors are never changed once computed, hence the compression ratio in some instances is low. The lack of accuracy of TT-ICE is likely due to a loss of orthogonality in the basis, a common problem when expanding a basis in a Gram-Schmidt fashion \cite{carson_loss_2025}. Such orthogonality loss can be avoided by adding a step of TT-rounding after every increment. We perform experiments with this approach but we omit them here as their run time exceeds the one of TT-ICE alone.

\begin{figure}[pos=!htbp]
    \centering
    \includegraphics[width=0.95\linewidth]{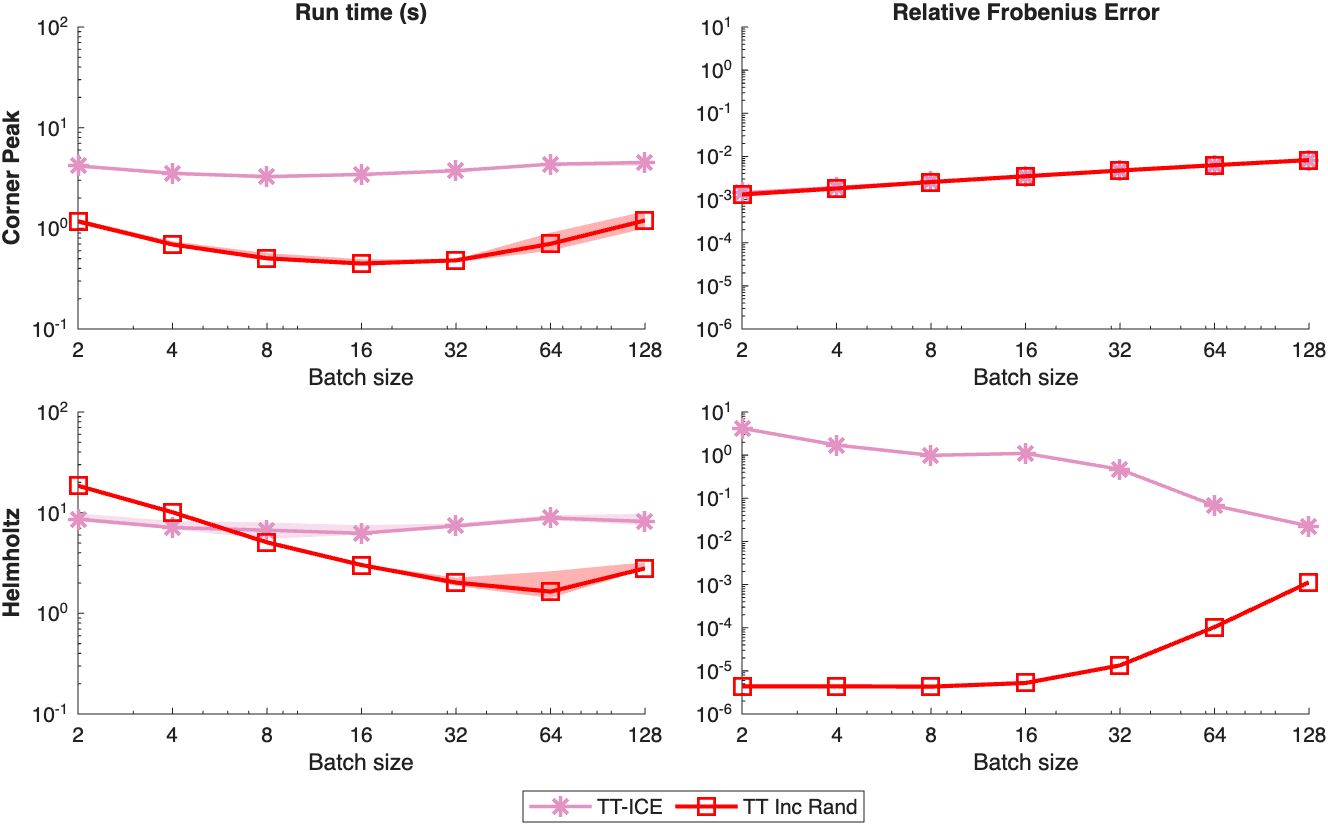}
    \caption{Left column: run time comparison of incremental methods on the Corner Peak (top) and Helmholtz Green's function (bottom) examples. Right column: Relative Frobenius error obtained. The markers show the median over 10 independent trials, shaded regions track
    the 25th and 75th percentiles. The relative Frobenius error for the Corner Peak function is indistinguishable for both methods. }
    \label{fig:times_compRat_errs_paper_fixedRanks_log}
\end{figure}

To test the fixed-rank method, \cref{alg:randomized_tt_incremental_decomposition_fixed_ranks}, we fix the output ranks and, similarly to the last test, we process $\T{X}$ in different batch sizes until $512$ is reached. The fixed desired output ranks are $[6, 6, 6, 6]$ for Corner Peak and $[10, 60, 70, 15]$ for Helmholtz. These were chosen by checking the TT ranks of the output tensor after running TT-SVD with tolerance $10^{-6}$. As seen in \cref{fig:times_compRat_errs_paper_fixedRanks_log}, randomized TT Incremental has the lowest run time of both the incremental algorithms in both cases. TT-ICE cannot change the basis once it's chosen; it can only append more vectors, so once the target ranks are reached, the basis is fixed. This is the reason for the low accuracy in the Helmholtz case. The randomized TT Incremental method can modify such basis and hence obtain good accuracy while keeping the run time low. 

\subsection{Tensor Train Streaming Dynamic Mode Decomposition}
\label{ssec:tt_streaming_dmd}

\subsubsection{Fluid Dynamics 2D Simulation}
\begin{figure}[pos=!htbp]
    \centering
    \includegraphics[width=0.9\linewidth]{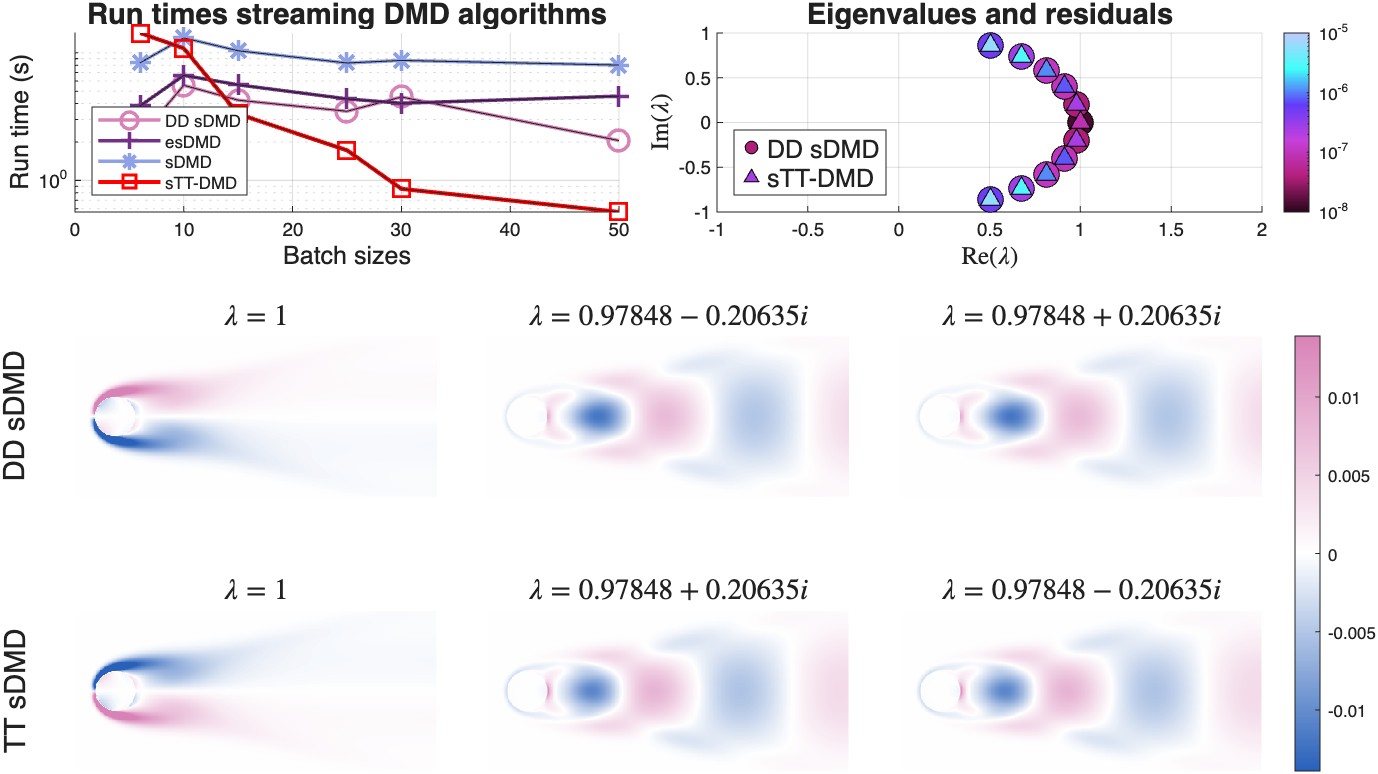}
    \caption{Results after applying the streaming DMD algorithm in \cite{drmac_new_2026} (DD sDMD), the efficient streaming DMD \cite{kale_efficient_2025} (esDMD), the original streaming DMD \cite{hemati_dynamic_2014}, and our randomized streaming Tensor Train DMD algorithm (sTT-DMD) to the 2D fluid dynamics simulation data set. Top left: run time of processing the whole data set using different batch sizes. Top right: eigenvalues and their residuals for DD sDMD and sTT-DMD using a batch size of $25$. Bottom: top 3 DMD modes from left to right using DD sDMD and TT sDMD. }
    \label{fig:example2d_batch25.png}
\end{figure}

Our first DMD test is done with a 2D fluid dynamics simulation data set, commonly used for benchmarking DMD algorithms. Such snapshots arise from a numerical simulation of a flow past a circular cylinder. The data was obtained from \cite{kutz_dynamic_2016} and was generated by direct numerical simulation of the incompressible Navier-Stokes equations. Time integration was done using a third-order Runge-Kutta scheme with $\Delta t = 0.02$ and snapshots of the vorticity field are recorded every $10 \Delta t = 0.2$. The data set consists of $151$ snapshots of the vorticity field on a $449 \times 199$ grid. All snapshots are taken after the flow has settled onto the periodic limit cycle. This data set is well suited for matrix-based algorithms as the singular values of the accumulation matrix decay rapidly. The exact Koopman eigenvalues lie on the unit circle, providing a good reference for the methods tested while the residual is $\|r_{j}\|_{2} = \| \Mx{A} z_{j} - \lambda_{j}z_{j}\|_{2}$ as explained in \cref{ssec:dynamic_mode_decomposition}. The results are presented in \cref{fig:example2d_batch25.png}. 

As seen in \cref{fig:example2d_batch25.png}, the fastest of the matrix-based streaming DMD algorithms is the one basis approach from \cite{drmac_new_2026}, DD sDMD. Although this is a small accumulation tensor, our randomized streaming Tensor Train DMD (sTT-DMD) method achieves a speedup of almost $4 \times$ when using batches of size $50$. For batches of size $25$ we get a speedup of $2 \times$ with respect to DD sDMD while achieving comparable eigenvalues and residuals. The DMD modes produced by the matrix based algorithms and our randomized TT counterpart are virtually indistinguishable except for sign flips. Note that sTT‑DMD is slower than the matrix methods at batch sizes smaller than $10$.

\subsubsection{Fluid Dynamics 3D Simulation}
As a second test we use a 3D simulation of a similar system inspired by the one used in \cite{klus_tensor-based_2018}. Such simulation arises from the 3D incompressible Navier-Stokes equations with kinematic viscosity $\nu = 5 \times 10^{-3}$. The domain is the box $\mathcal{D} = [0, 25] \times [0, 15] \times [0, 10]$ and contains a spindle-shaped obstacle whose axis runs along $z$ through $(x, y) = (5, 7.5)$. The obstacle's radius varies smoothly from $0.4$ at $z = 0$ and $z = 10$ to $0.8$ at $z = 5$. A uniform inflow $u = (1, 0, 0)$ is imposed at $x = 0$. The mean obstacle diameter is $D = 1.2$ and the Reynolds number is $\text{Re} = 240$. Unlike the 2D example, the fluid starts at rest. We solve the equations and time step the solution using Firedrake \cite{FiredrakeUserManual}. The obstacle is represented by Brinkman volume penalization \cite{angot_penalization_1999} in which the momentum equation gets an extra drag term including a smoothed indicator of the solid. This term drives the velocity to zero inside the body. We discretize in space with Taylor-Hood elements. For time stepping the solution we use implicit Euler with $\Delta t = 0.02$. To obtain the snapshots, the velocity is interpolated from the unstructured mesh onto a regular $150 \times 90 \times 60$ Cartesian grid, with points inside the obstacle set to zero. The snapshots represent the magnitude of the velocity at these Cartesian grid points. We ran the simulation for $t \in (0, 100)$ but kept the snapshots corresponding to $t \in (50, 100)$ resulting in 2400 snapshots. We kept these snapshots as they represent the quasi-periodic state of the simulation. The resulting tensor $\T{X} \in \R^{150 \times 90 \times 60 \times 2400}$ has around $2 \times 10^{9}$ entries. 

This tensor is too large to load at once in MATLAB on our 16 GB machine, hence it was stored in batches of $100$ and loaded incrementally. The data naturally arrives then as a stream of time slices, a single snapshot takes about $3$ MB, the full tensor about $8.1$ GB in single precision. The algorithms in this example use single precision as well.

The dynamics in this example are not expected to closely resemble those in the 2D case. A clean periodic limit cycle is expected in the 2D example. In the 3D case and using this Reynolds number, the wake is not exactly periodic. Furthermore, the obstacle's diameter changes along the $z$ axis, the local Reynolds number runs from around $160$ to $320$. Obstacles like this one typically show zones shedding at different frequencies. The result is then often quasi-periodic. 

\begin{figure}[pos=!htbp]
    \centering
    \includegraphics[width=0.9\linewidth]{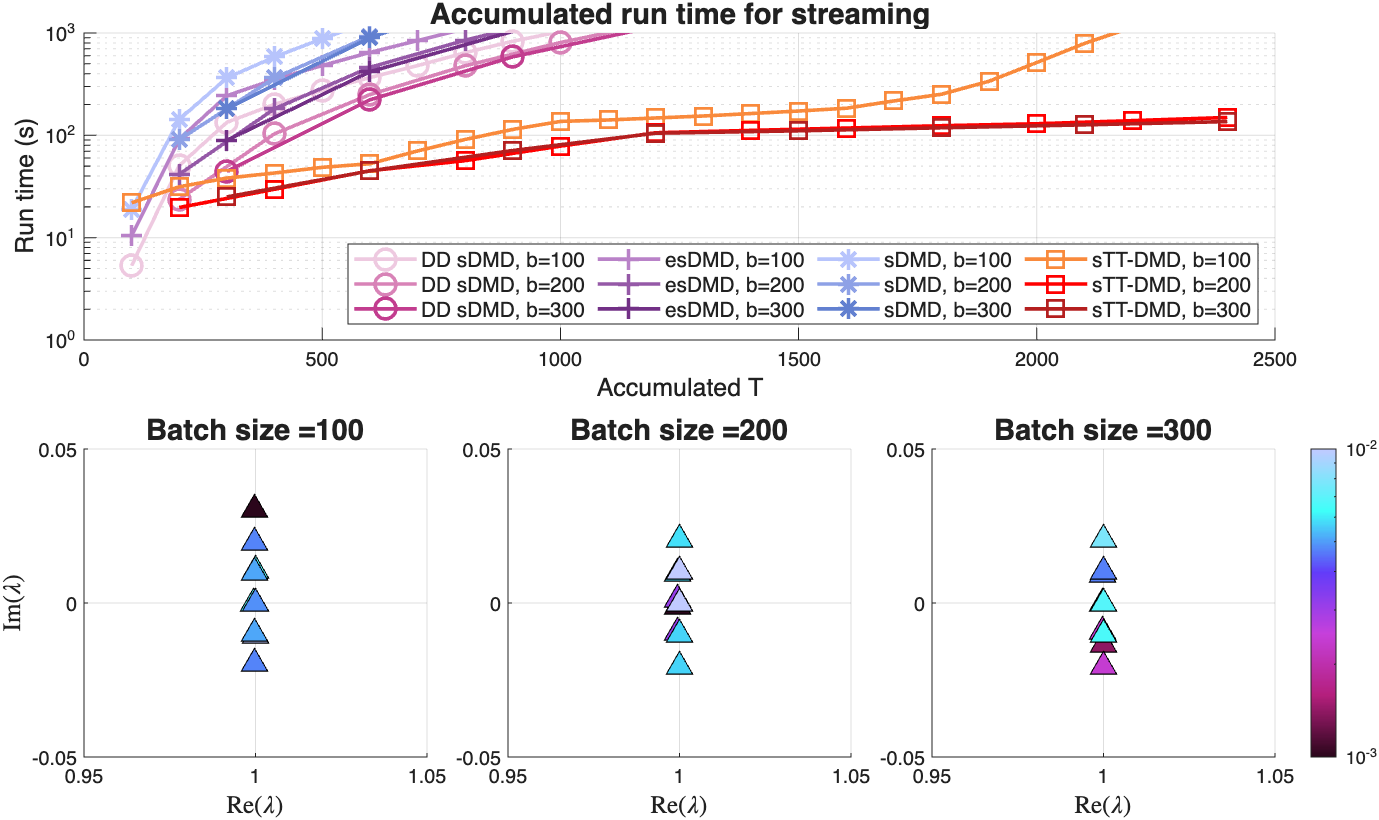}
    \caption{Results after applying the streaming DMD algorithm in \cite{drmac_new_2026} (DD sDMD), the efficient streaming DMD \cite{kale_efficient_2025} (esDMD), the original streaming DMD \cite{hemati_dynamic_2014}, and our randomized streaming Tensor Train DMD algorithm (sTT-DMD) to the 3D fluid dynamics simulation example. For the $2400$ snapshots the batch sizes considered are $b = 100, 200, 300$. }
    \label{fig:Accumulated_time_Eigenvalues_3D.png}
\end{figure}

\begin{figure}[pos=!htbp]
     \centering
     \begin{subfigure}[b]{0.49\textwidth}
         \centering
         \includegraphics[width=\textwidth]{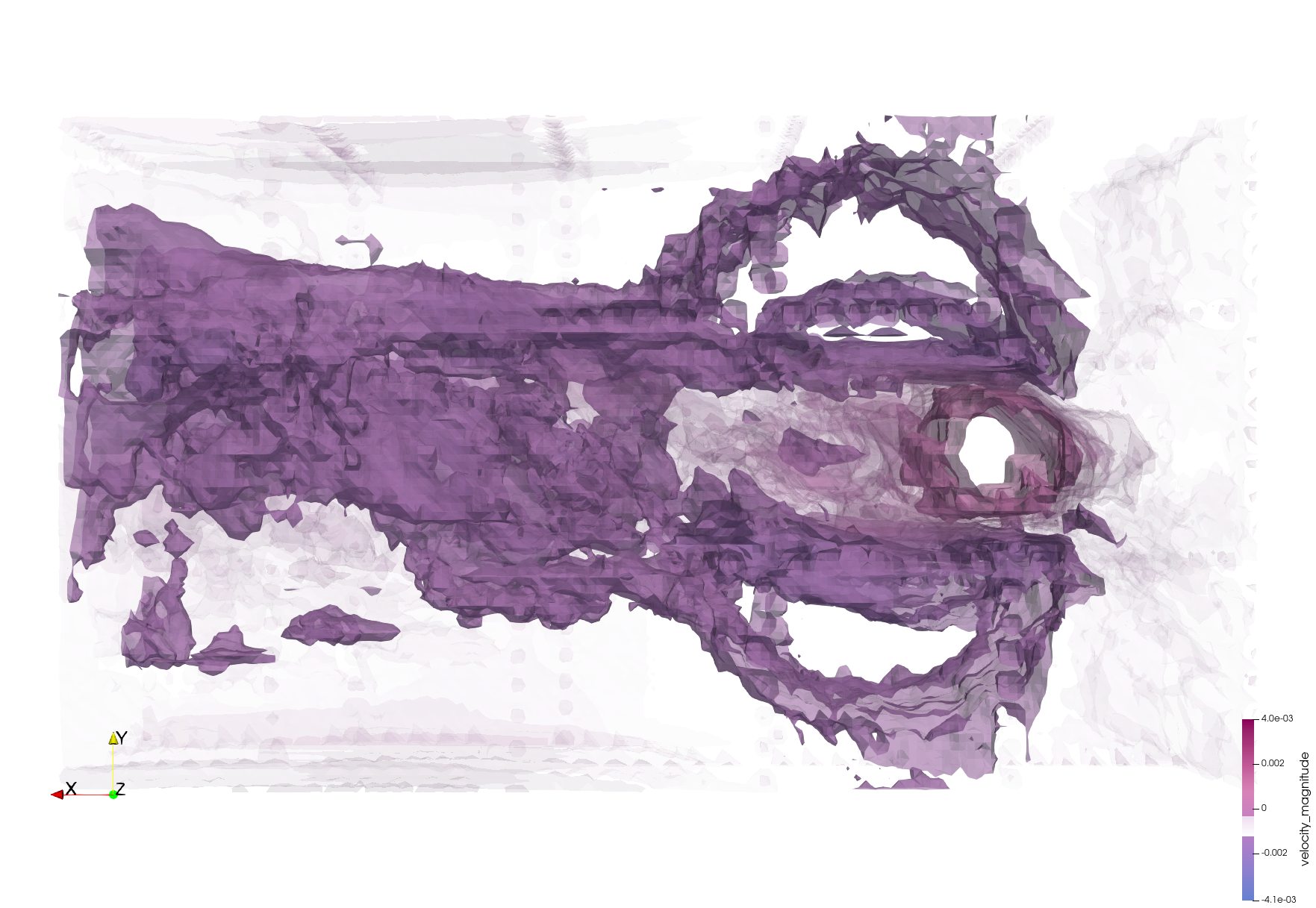}
     \end{subfigure}
     \hfill
     \begin{subfigure}[b]{0.49\textwidth}
         \centering
         \includegraphics[width=\textwidth]{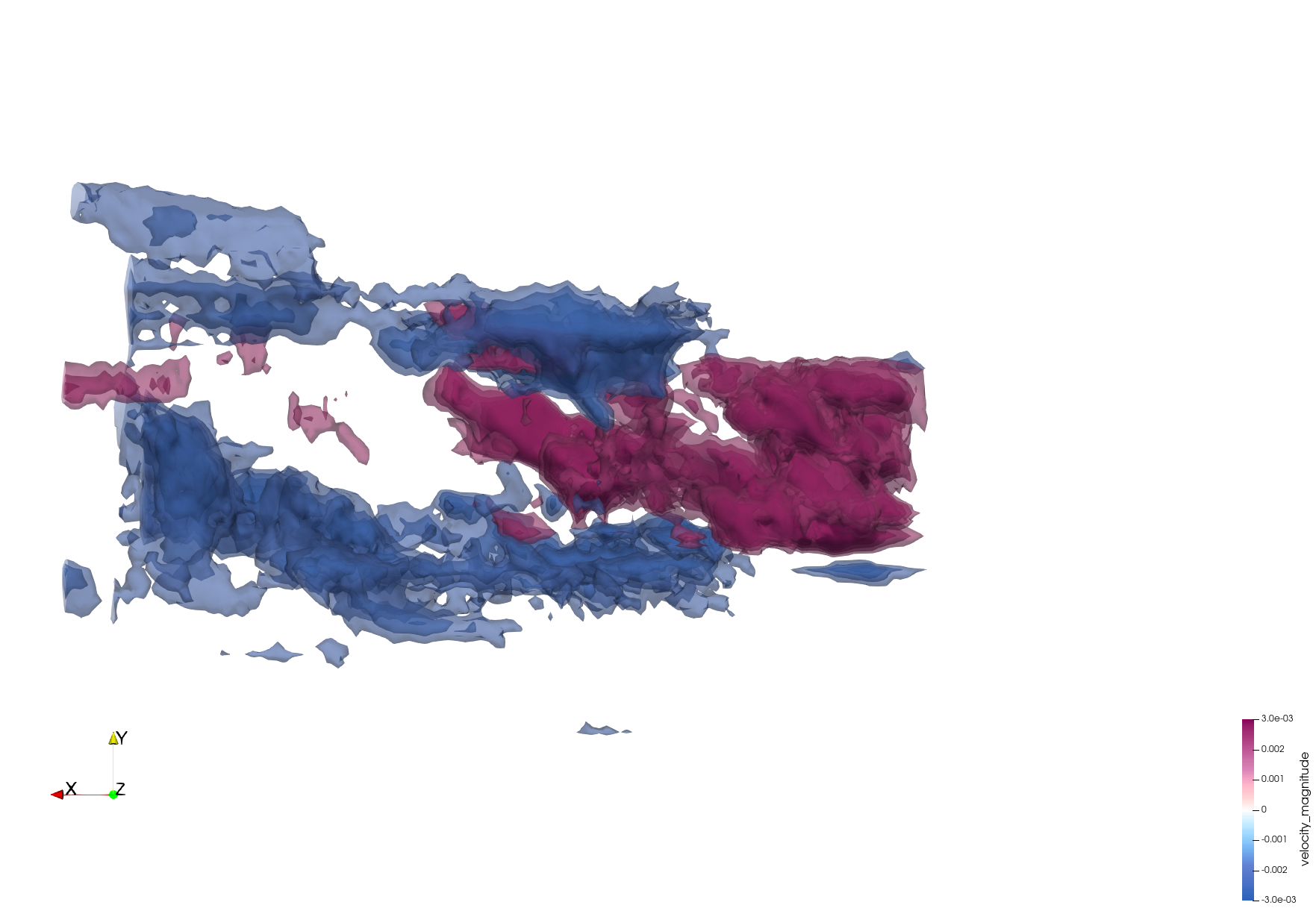}
     \end{subfigure}
     \\
     \begin{subfigure}[b]{0.49\textwidth}
         \centering
         \includegraphics[width=\textwidth]{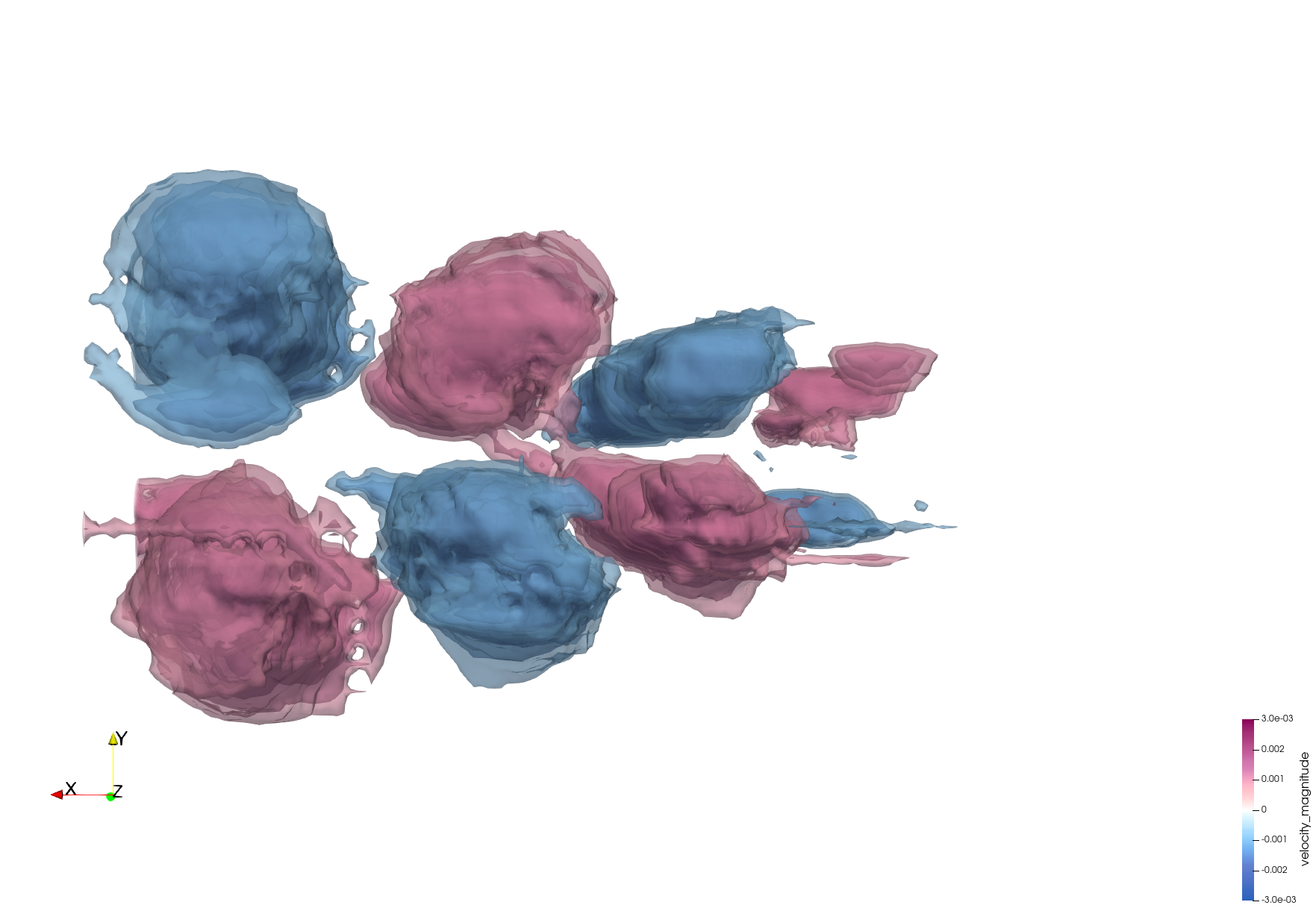}
     \end{subfigure}
     \hfill
     \begin{subfigure}[b]{0.49\textwidth}
         \centering
         \includegraphics[width=\textwidth]{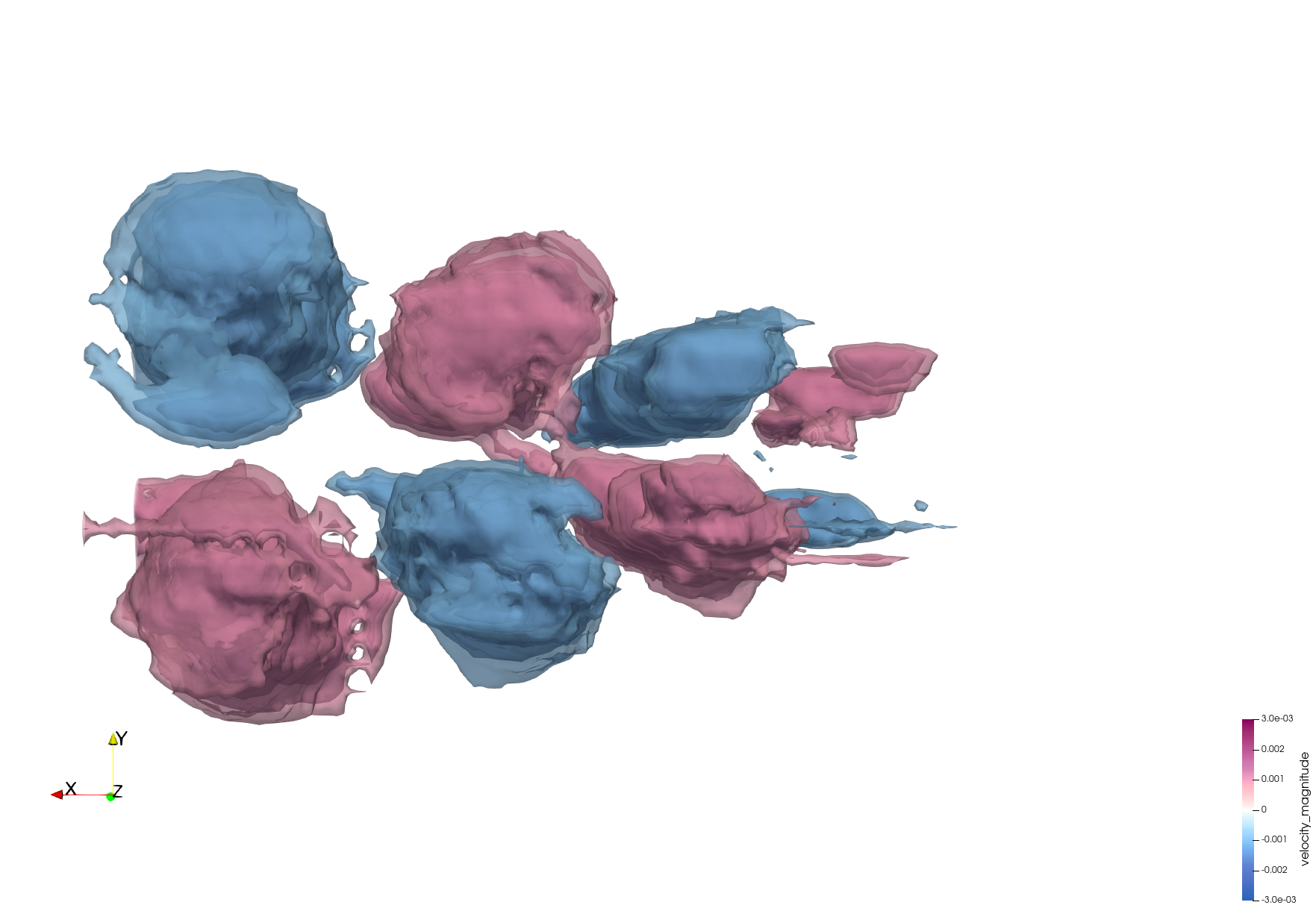}
     \end{subfigure}
     \\
     \begin{subfigure}[b]{0.49\textwidth}
         \centering
         \includegraphics[width=\textwidth]{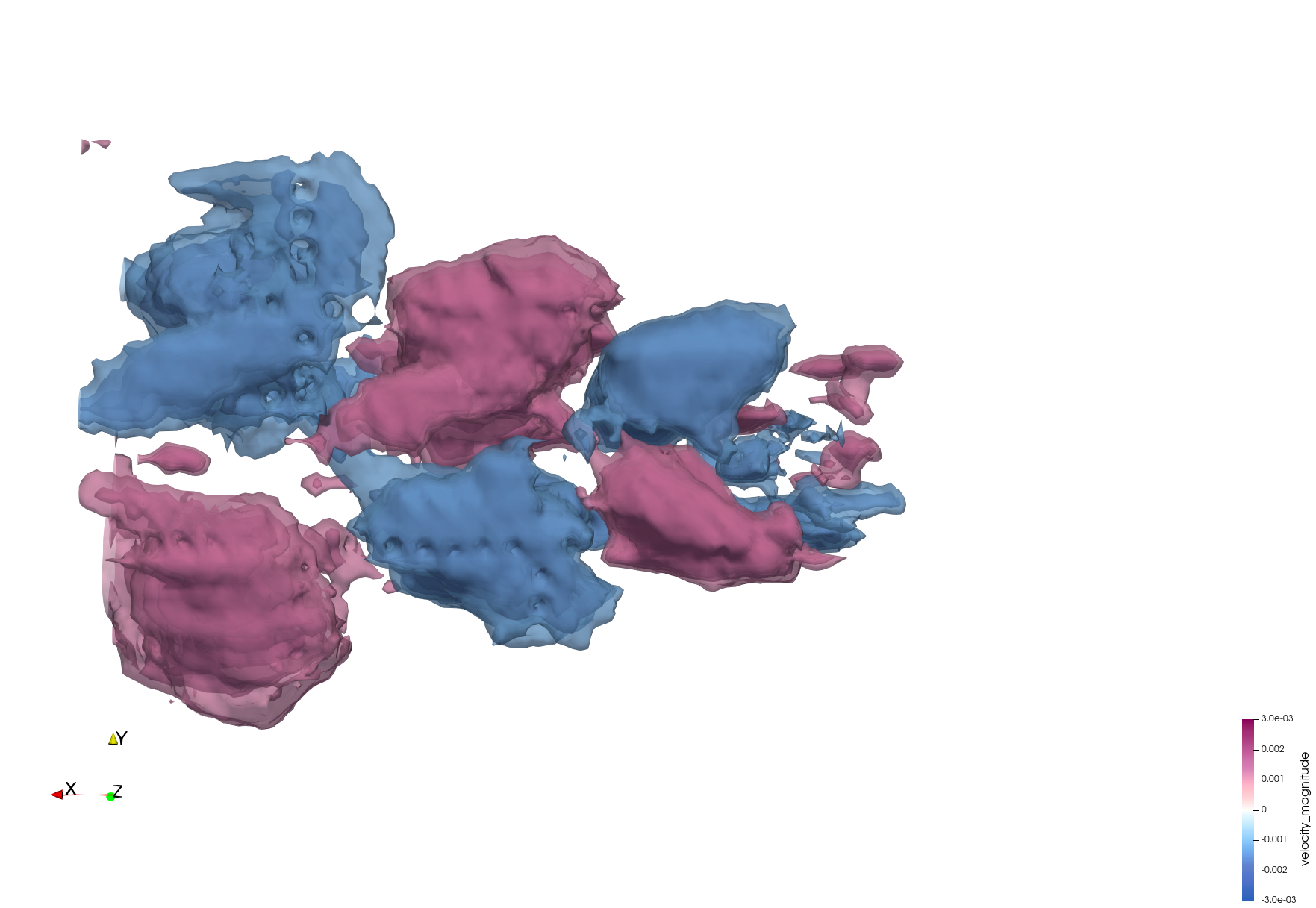}
     \end{subfigure}
     \hfill
     \begin{subfigure}[b]{0.49\textwidth}
         \centering
         \includegraphics[width=\textwidth]{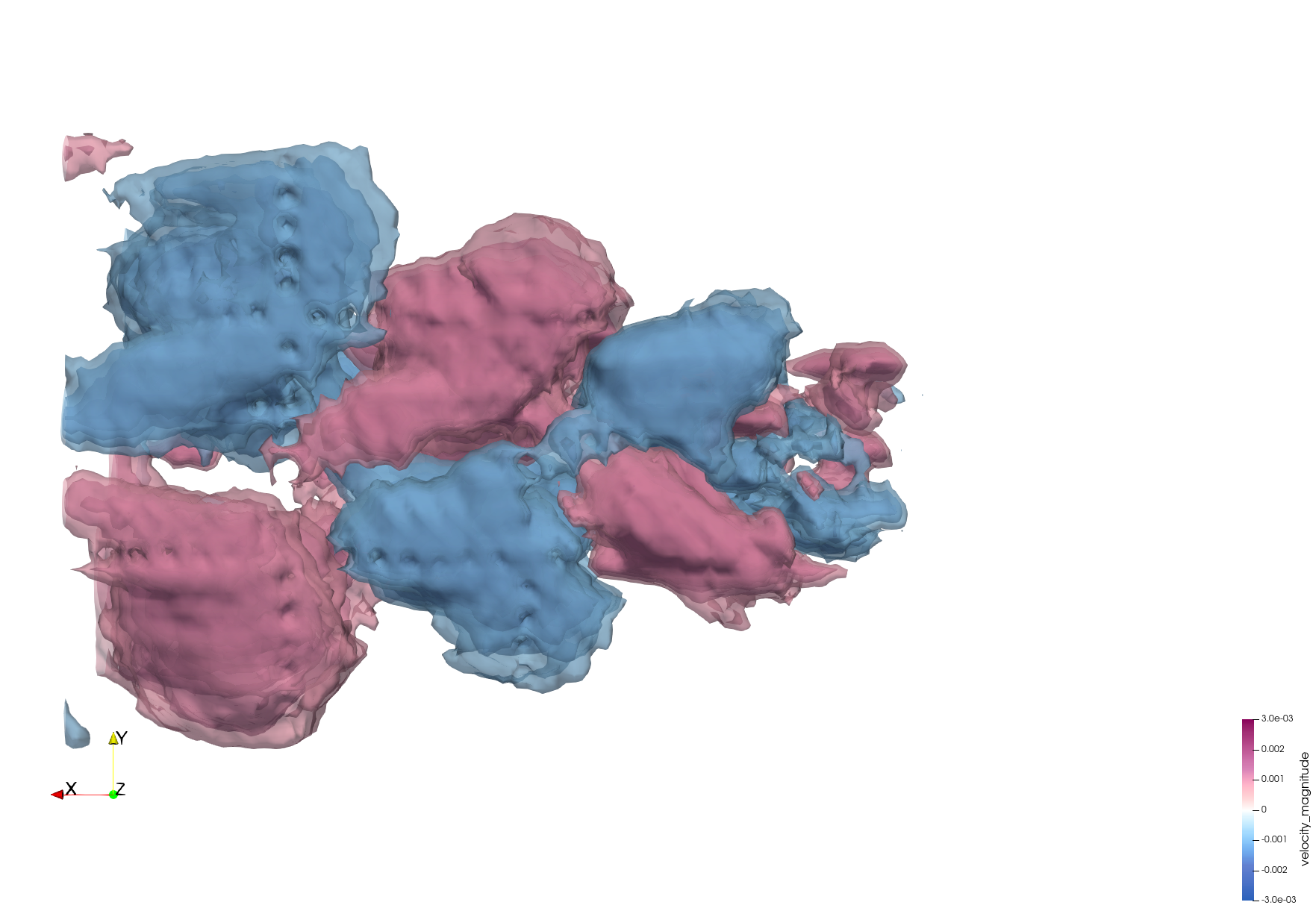}
     \end{subfigure}
        \caption{Top $6$ DMD modes closest to $1$ for 3D fluid dynamics simulation. The modes are visualized by iso-surfaces of the velocity magnitude computed with sTT-DMD using $240$ as batch sizes and tolerance $10^{-2}$.}
        \label{fig:dmd_modes_3D}
\end{figure}

We set the desired tolerance of our randomized streaming Tensor Train method to $10^{-2}$. For this run time report we consider the time required to form the initial Tensor Train using the first batch of snapshots. As seen in \cref{fig:Accumulated_time_Eigenvalues_3D.png}, the matrix-based methods reach the run time tolerance of $10^{3}$ seconds after accumulating around $600$ snapshots for sDMD and $1100$ for DD sDMD. A speedup comparison is therefore not possible, since the matrix-based methods do not finish within the time limit. The eigenvalues reported are quite similar while their residuals vary from $2.69 \times 10^{-2}$ for batch size $100$ to $8.06 \times 10^{-4}$ for batch size $300$. These residuals lie within the prescribed tolerance of $10^{-2}$ for the incremental Tensor Train decomposition. The DMD modes computed with batch size $240$ can be found in \cref{fig:dmd_modes_3D}.

\section{Conclusion}
\label{sec:conclusion}

We introduced two new randomized TT incremental algorithms: a fixed-rank and an adaptive one. We used KRP structured sketching techniques, although other structures can be used in practice, such as TTStack \cite{cazeaux_linear-scaling_2026}. Our adaptive algorithm improves upon existing methods: it maintains a desired error tolerance independently of the batch size considered, changes the basis spanning the column spaces of the unfoldings of the accumulation tensor, maintains strict orthogonality of this basis, and achieves significant speedups.

We compared batch processing against computing the TT decomposition of the full tensor. The proposed algorithm achieves accuracy within one order of magnitude of the deterministic TT-SVD applied to the full tensor, while achieving a speedup of up to $10\times$. Compared to previously proposed methods, our randomized approach is within an order of magnitude from the prescribed accuracy while achieving compression ratios comparable to TT-SVD. 

Combining Dynamic Mode Decomposition (DMD) with our adaptive algorithm yields the streaming Tensor Train Dynamic Mode Decomposition (sTT-DMD). On low dimensional (2D) simulations, our approach matches the accuracy of its matrix counterparts while yielding up to $4 \times$ in speedup compared to the fastest matrix based method. In our 3D experiment, the matrix based algorithms did not finish within $10^{3}$ s once about $1000$ snapshots had accumulated. Our method handles this case without difficulty whenever the batch sizes are not too small.

\section{Declaration of generative AI and AI-assisted technologies in the manuscript preparation process}

During the preparation of this work the authors used Claude and Claude code in order to assist in the generation of the 3D fluid dynamics simulation using Firedrake, change part of the code from Python to MATLAB, and rename variables across various files. After using these tools, the authors reviewed and edited the code as needed. The authors take full responsibility for the content of the published article.


\bibliographystyle{cas-model2-names}

\bibliography{reference}


\end{document}